\documentclass[11pt,twoside,leqno]{article}
\usepackage[T1]{fontenc}
\usepackage{newtxtext}
\usepackage{amsmath,amsthm,newtxmath}
\usepackage[paperwidth=6.75in,paperheight=10in,hcentering,
  textwidth=360pt,top=75.15pt,textheight=550pt,
  headheight=14pt,headsep=14pt,footskip=14pt]{geometry}
\usepackage[protrusion=false]{microtype}
\usepackage{algorithm,algorithmic}
\usepackage{tikz}
\usepackage[hyperfootnotes=false]{hyperref}
\definecolor{refblue}{RGB}{0,0,100}
\hypersetup{colorlinks=true,linkcolor=refblue,citecolor=refblue,
  urlcolor=refblue,bookmarksopen=true,
  pdfkeywords={Minimax prediction, projected nearest neighbor, soft sparsity,
    convex polytope, Gaussian width, Kolmogorov width, greedy algorithm}}
\title{Sharp worst-case minimax risk bounds for\\
projected nearest neighbor estimators}
\author{Li Zhang}
\newcommand{\affiliation}{Microsoft}
\date{December 2026}

\makeatletter
\renewcommand{\normalsize}{%
  \@setfontsize\normalsize{11}{13.1}%
  \abovedisplayskip 7pt plus 2pt minus 3pt
  \belowdisplayskip \abovedisplayskip
  \abovedisplayshortskip 2pt plus 2pt
  \belowdisplayshortskip 5pt plus 2pt minus 2pt
  \let\@listi\@listI}
\renewcommand{\small}{\@setfontsize\small{9}{11}}
\renewcommand{\footnotesize}{\@setfontsize\footnotesize{9}{11}}
\normalsize
\DeclareMathSizes{11}{11}{8.36}{6.5}
\DeclareMathSizes{9}{9}{7.6}{5.5}
\newcommand{\folio}{{\normalfont\fontsize{10}{11}\selectfont\thepage}}
\def\ps@paper{%
  \def\@oddhead{\normalfont\small\hfil SHARP RISK BOUNDS FOR PROJECTED NEAREST NEIGHBORS\hfil\llap{\folio}}%
  \def\@evenhead{\normalfont\small\rlap{\folio}\hfil
    \ifx\@author\@empty RESEARCH MANUSCRIPT\else\MakeUppercase{\@author}\fi\hfil}%
  \let\@oddfoot\@empty\let\@evenfoot\@empty}
\def\ps@opening{%
  \def\@oddhead{\normalfont\fontsize{6}{7}\selectfont
    \vbox{\hbox{\itshape Research manuscript}\hbox{\@date}}\hfil}%
  \def\@oddfoot{\hfil\folio\hfil}}
\renewcommand{\maketitle}{%
  \thispagestyle{opening}%
  {\centering\bfseries\rule{0pt}{29.6pt}\MakeUppercase{\@title}\par}%
  \vspace{12pt}%
  \ifx\@author\@empty\else
    {\centering\textsc{By \@author}\par
     \small\itshape\affiliation\par}\vspace{6pt}%
  \fi
}
\renewenvironment{abstract}
  {\par\vspace{8pt}\small\leftskip=42pt\rightskip=42pt\parindent=16pt\indent\ignorespaces}
  {\par}
\renewcommand{\footnoterule}{\kern-3pt\hrule width 66pt height .22pt\kern2.78pt}
\renewcommand{\@makefntext}[1]{\parindent12pt\indent\llap{\@makefnmark}#1}
\renewcommand{\@seccntformat}[1]{{\upshape\csname the#1\endcsname.}\enspace}
\newcommand{\withperiod}[1]{#1\textup{.}}
\renewcommand{\section}{\@startsection{section}{1}{\parindent}%
  {17pt plus 3pt minus 3pt}{-1em}{\normalfont\normalsize\bfseries\withperiod}}
\renewcommand{\subsection}{\@startsection{subsection}{2}{\parindent}%
  {14pt plus 3pt minus 3pt}{-1em}{\normalfont\normalsize\itshape\withperiod}}
\newcommand{\backheading}[1]{%
  \par\addvspace{16pt plus 3pt minus 3pt}\phantomsection
  \addcontentsline{toc}{section}{#1}%
  {\centering\normalfont\MakeUppercase{#1}\par}\nobreak\vskip 7pt}

\long\def\@makecaption#1#2{\vskip 7pt\small\noindent\textsc{#1}.\quad\textit{#2}\par}
\renewenvironment{thebibliography}[1]
  {\backheading{References}\small
   \list{\@biblabel{\arabic{enumiv}}}{%
     \usecounter{enumiv}\leftmargin20pt\itemindent0pt
     \labelwidth15pt\labelsep5pt\parsep0pt\itemsep0pt plus 1pt\topsep0pt\partopsep0pt}%
   \interlinepenalty=10000\sfcode`\.=1000\relax}
  {\endlist}
\makeatother

\SetTracking{encoding=T1,shape=sc}{55}
\newcommand{\statementfont}{\normalfont\scshape\lsstyle}
\newtheoremstyle{paper}{12pt plus 2pt minus 3pt}{12pt plus 2pt minus 3pt}
  {\itshape}{12pt}{\statementfont}{.}{1em}{}
\newtheoremstyle{note}{12pt plus 2pt minus 3pt}{12pt plus 2pt minus 3pt}
  {\normalfont}{12pt}{\statementfont}{.}{1em}{}
\theoremstyle{paper}
\newtheorem{theorem}{Theorem}
\newtheorem{lemma}{Lemma}
\theoremstyle{note}
\newtheorem{remark}{Remark}
\newcommand{\proofend}{\unskip\nobreak\quad\(\square\)}

\DeclareMathOperator{\conv}{conv}
\DeclareMathOperator{\rank}{rank}
\DeclareMathOperator{\lin}{span}
\DeclareMathOperator{\diam}{diam}
\DeclareMathOperator{\diag}{diag}
\DeclareMathOperator{\tr}{tr}
\DeclareMathOperator{\vol}{vol}
\newcommand{\R}{\mathbb R}
\newcommand{\E}{\mathbb E}

\newcommand{\norm}[1]{\lVert #1\rVert}
\newcommand{\ip}[2]{\langle #1,#2\rangle}
\newcommand{\Rpnn}{R_{\mathrm{PNN}}}
\newcommand{\doi}[1]{\href{https://doi.org/#1}{doi:\nolinkurl{#1}}}
\newcommand{\arxiv}[1]{\href{https://arxiv.org/abs/#1}{arXiv:#1}}

\begin{document}
\maketitle
\begin{abstract}
We prove a sharp worst-case risk bound of projected
nearest neighbor (PNN) estimators~\cite{zhang} in the Gaussian sequence model over
$\ell_q$-hulls $0<q\leq1$. For $p$ constraints, we show that the PNN risk is bounded
by $O_q((\log p/\log\log p)^{(2-q)/(4-q)})$, improving the bound of
$O_q((\log p)^{1-q/2})$ in~\cite{zhang}. In particular, when $q=1$, the bound becomes $O((\log p/\log\log p)^{1/3})$.
We give lower bound construction to show this bound is tight. In addition, we present an
efficient algorithm to select the projection achieving this bound, which leading to a
polynomial time estimator for $q=1$ with risk $O((\log p/\log\log p)^{1/3})$, improving the $O(\log p)$ bound in~\cite{zhang}.
This has represented the best known worst-case risk bound for arbitrary designs with $\ell_1$-constraint.
\end{abstract}
\begingroup
\renewcommand{\thefootnote}{}
\footnotetext{\textit{MSC2020 subject classifications.} Primary 62C20;
  secondary 62J05, 62G20.\par
  \indent\textit{Key words and phrases.} Minimax risk, linear regression,
  soft sparsity, projected nearest neighbor estimator,
  local Gaussian width, Kolmogorov width, greedy algorithm.}
\endgroup

\section{Introduction}\label{sec:introduction}
We study the minimax prediction risk of the \emph{projected nearest
neighbor} (PNN) estimators of Zhang~\cite{zhang}. A PNN copies the
observation on a fixed subspace and fits a nearest point in the
projected parameter set on its orthogonal complement. For prediction
over an $\ell_q$-ball, Zhang showed that for every design with $p$
columns some PNN has risk at most $O_q((\log p)^{1-q/2})$ times the
minimax risk. The paper left open whether this bound is tight.

In this paper, we close the gap by showing a tight worst case bound of the minimax risk of PNN.
We prove that for each fixed $0<q\leq1$, the worst case minimax risk is of order $\Theta((\log p/\log\log p)^{(2-q)/(4-q)})$.
At $q=1$ this improves $O(\sqrt{\log p})$ to
$O((\log p/\log\log p)^{1/3})$. For the matching lower bound we
construct a design of spikes and cube corners in orthogonal subspaces
on which every fixed projection incurs a loss of at least this order.

The proof of the PNN upper bound uses sparse aggregation twice.
To bound the risk of the nearest neighbor fit, we approximate possible
errors by combinations of a few columns. To lower bound the minimax
risk, we start with the maximum-volume simplex in~\cite{zhang},
Lemma~19. Instead of inscribing an Euclidean ball as in that paper,
we form many distinguishable signals by choosing different small
subsets of its vertices. The number of such choices strengthens the
lower bound in terms of Kolmogorov widths and gives a stronger lower
bound estimate for the optimal minimax risk.

The matching lower bound on the \emph{PNN risk ratio} extends a
different argument in~\cite{zhang}, Lemma~7. In the ellipsoid
example there, copying the single long axis suffices. We replace that axis
by the spikes of a higher-dimensional $\ell_1$-ball, so that copying
all the spike coordinates is itself costly, which leads to a matching
lower bound for PNN.

We use the maximum-volume simplex only to prove the minimax lower
bound. To choose the projection, we repeatedly add a column farthest
from the current span. Comparing the resulting radius with the
Kolmogorov width at a smaller rank suffices to prove the same risk
bound, without computing a width or maximizing a volume.

\subsection{Problem setup}\label{sec:model}
Let $x_1,\ldots,x_p\in\R^n$, $p\geq2$, and $X=[x_1,\ldots,x_p]$.
In the regression problem the set of possible means is the
\emph{$\ell_q$-hull}
\[
 K=XB_q^p,\qquad B_q^p=\left\{\beta\in\R^p:
                       \sum_{i=1}^p|\beta_i|^q\leq1\right\}.
\]
At $q=1$ we also allow $K=\conv\{x_1,\ldots,x_p\}$, with no
restriction on the position of the origin. Thus $p$ counts columns
in the regression problem and listed points in the polytope problem.
For $XB_1^p$ the corresponding polytope has at most $2p$ vertices.

We observe $Y=\theta+g\sigma$, where $\theta\in K$,
$g\sim N(0,I_n)$ and $\sigma>0$ is known. For an estimator $M$,
define its risk and the minimax risk by
\begin{equation}\label{eq:risk}
 R_M(K,\sigma)=\sup_{\theta\in K}\E_\theta\norm{M(Y)-\theta}^2,\qquad
 R^*(K,\sigma)=\inf_M R_M(K,\sigma).
\end{equation}
Here $\norm{\cdot}$ is the Euclidean norm. For each $K$ and $\sigma$
the infimum is over all measurable estimators, not necessarily taking
values in $K$.

For a nonempty compact set $S$, let $\Pi_S$ denote a measurable
choice of a nearest point in $S$. The bounds below hold for any
choice of a global minimizer. For an orthogonal projection $P$ of
rank $k$, put $Q=I-P$, so $\rank Q=n-k$.
The PNN associated with $P$ and the minimax risk within this family are
\begin{equation}\label{eq:pnn}
 H_P(Y)=PY+\Pi_{QK}(QY),\qquad
 \Rpnn(K,\sigma)=\inf_P R_{H_P}(K,\sigma).
\end{equation}
Write $R_P(K,\sigma)=R_{H_P}(K,\sigma)$, abbreviated to $R_P$.
The projection $P$ may depend on
$X,q$ and $\sigma$, but not on $Y$. We fit over $QK$, not the
intersection of $K$ with the range of $Q$, and do not project the
sum back onto $K$.

Take $x_0=0$ for $XB_q^p$. For an arbitrary polytope choose any
known $x_0\in K$, for example, $x_1$. Let
$v_i=(x_i-x_0)/\sigma$, $T=(K-x_0)/\sigma$ and $\mu=(\theta-x_0)/\sigma$.
Applying the same transformation to the observation gives $y=\mu+g$. Both the
minimax risk and the risk of any fixed PNN are divided by $\sigma^2$
under this transformation. Write
\begin{equation}\label{eq:scales}
 m=R^*(T,1)=R^*(K,\sigma)/\sigma^2,\quad
 \nu=2/q-1,\quad \alpha=\frac{\nu}{2\nu+1}=\frac{2-q}{4-q}\,.
\end{equation}

Throughout the paper, logarithms are natural unless otherwise specified. To include small
values of $p$, we use $\log\log p$ to mean $\max\{1,\log(\log p)\}$.
The subscript $q$ on $\lesssim_q$, $\asymp_q$ and $O_q$ hides constants
only dependent on $q$.

\subsection{Main results}\label{sec:results}
For a given $P$, let $d$ be the ratio of the radius of $QK$ about
$Qx_0$ to the noise standard deviation $\sigma$:
\[
 d=\Delta(P)=\frac{\max_{\theta\in K}\norm{Q(\theta-x_0)}}{\sigma}
   =\frac{\max_i\norm{Q(x_i-x_0)}}{\sigma}
   =\max_i\norm{Qv_i}\,.
\]
Equivalently, $d$ is the radius of normalized $QT$ about the origin.

\begin{theorem}\label{th:upper}
For an orthogonal
projection $P$ of rank $k$, with $m=R^*(K,\sigma)/\sigma^2$,
\begin{equation}\label{eq:refined}
 R_P(K,\sigma)\lesssim_q k\sigma^2+
 \min\bigl\{n-k,\,d^2,\,d^q(\log p)^{1-q/2},\,
            d^{2q/(4-q)}(m\log p)^\alpha\bigr\}\,\sigma^2\,.
\end{equation}
Furthermore, there is a projection $P$ such that
\[
 R_P(K, \sigma)\lesssim_q
 \left(\frac{\log p}{\log\log p}\right)^{(2-q)/(4-q)}R^*(K,\sigma)\,.
\]
\end{theorem}

Both bounds are invariant to the choice of units. Multiplying the
design points, $x_0$ and $\sigma$ by the same $a>0$ leaves $d$ and $m$,
and hence every term inside the minimum, unchanged. Both $R_P$ and
$R^*$ are multiplied by $a^2$.

\begin{theorem}\label{th:lower}
For each fixed $0<q\leq1$ and all sufficiently large $p$, there is a
design $X$ with $p$ columns such that for $K=XB_q^p$
and every orthogonal projection $P$,
\[
 R_P(K, \sigma)\gtrsim_q
 \left(\frac{\log p}{\log\log p}\right)^{(2-q)/(4-q)}R^*(K,\sigma)\,.
\]
\end{theorem}

To choose the projection, start with $P_0=0$. Given $P_k$, enlarge
its range by a column $v_i$ farthest from it and let $P_{k+1}$ project
onto the enlarged span. Break ties in the order of the columns.
Write $\Delta_k=\Delta(P_k)$ and put
\begin{equation}\label{eq:cutoff}
 k_{\max}=\left\lceil(\log p)^{2/(4-q)}
                         (\log\log p)^{(2-q)/(4-q)}\right\rceil\,.
\end{equation}

\begin{theorem}\label{th:algorithm}
For either model of Section~\ref{sec:model}, take $P=P_k$ at the
first $0\leq k\leq k_{\max}$ for which $\Delta_k^2\leq\max\{1,k\}$.
If there is no such $k$, take $P=0$. Then
\[
 R_P(K, \sigma)\lesssim_q
 \left(\frac{\log p}{\log\log p}\right)^{(2-q)/(4-q)}R^*(K,\sigma)\,.
\]

The computation of $P_k$ is clearly in polynomial time. When $q=1$, the full
PNN is computable in polynomial time with the same worst case risk bound.
\end{theorem}

The proofs of the three theorems are given in
Sections~\ref{pf:upper}, \ref{pf:lower} and~\ref{pf:algorithm},
respectively.

\emph{The case $q=1$.} For a fixed projection, (\ref{eq:refined}) gives
\[
 R_P(K,\sigma)\lesssim k\sigma^2+
 \min\{n-k,\,d^2,\,d\sqrt{\log p},\,(md^2\log p)^{1/3}\}\,\sigma^2\,.
\]
Here $k_{\max}=
\lceil((\log p)^2\log\log p)^{1/3}\rceil$. Let $P_{\rm alg}$ be the
projection returned by Algorithm~\ref{alg:pnn}. For every polytope $K$ with at most $p$
vertices and every $\sigma>0$, Theorems~\ref{th:upper} and~\ref{th:algorithm}
give
\[
 \Rpnn(K,\sigma)\leq R_{P_{\rm alg}}\lesssim
 \left(\frac{\log p}{\log\log p}\right)^{1/3}R^*(K,\sigma).
\]
By Theorem~\ref{th:lower}, no smaller order is possible even for
centrally symmetric polytopes. Table~\ref{tab:q1} compares the
guarantees in the regression setting common to both papers. The
lower bound concerns PNN, not arbitrary polynomial time estimators.

\begin{table}[!ht]
\caption{Risk relative to $R^*(XB_1^p,\sigma)$ for $q=1$ and $X\ne0$.}\label{tab:q1}
\centering\small
\smallskip
\renewcommand{\arraystretch}{1.15}
\begin{tabular*}{\linewidth}{@{\extracolsep{\fill}}lcc@{}}
\hline
Comparison & Zhang~\cite{zhang} & This paper \\
\hline
Best PNN, upper bound & $O(\sqrt{\log p})$ &
  $O((\log p/\log\log p)^{1/3})$ \\
Sharp worst case lower bound for PNN & Open (Remark~3) &
  $\Omega((\log p/\log\log p)^{1/3})$ \\
Polynomial time upper bound & $O(\log p)$ &
  $O((\log p/\log\log p)^{1/3})$ \\
Polynomial time algorithm & Randomized & Greedy, deterministic \\
\hline
\end{tabular*}
\end{table}

For the full range $0<q\leq1$, Theorems~\ref{th:upper} and~\ref{th:lower} give
\[
 \sup_{n,\,X\ne0,\,\sigma>0}
 \frac{\Rpnn(XB_q^p,\sigma)}{R^*(XB_q^p,\sigma)}
 \asymp_q \left(\frac{\log p}{\log\log p}\right)^{(2-q)/(4-q)}\,,
\]
for each fixed $q$.

The selected columns determine only the subspace. The nearest
neighbor computation uses the whole of $QK$, not the set generated
by the selected columns. In particular, $P=0$ means that we fit
over $K$ itself. For $q<1$ the fit is generally nonconvex.

The smallest residual radius attainable at rank at most $j$ is the
\emph{Kolmogorov width}
\begin{equation}\label{eq:kolmogorov}
 d_j(T)=\inf_{\rank P\leq j}\Delta(P)
       =\inf_{\dim L\leq j}\max_i\inf_{w\in L}\norm{v_i-w}\,,
\end{equation}
where $L$ ranges over linear subspaces. The greedy rule uses neither
$d_j(T)$ nor the minimax risk $m$.

\subsection{Intuition}\label{sec:intuition}
We explain the intuition, using $q=1$ and $\sigma=1$, so $T$ is a convex polytope
and $m=R^*(T,1)$.

\emph{A sharper local entropy bound on the projected body.}
A rank-$k$ PNN pays exactly $k$ to copy $Py$. The remaining risk is
that of nearest neighbor on $QT$. In the regression model, applying
Proposition~9 of Zhang~\cite{zhang} to $QX$ bounds this risk by
$O(d\sqrt{\log p})$, where $d$ is the radius of $QT$.
Minimizing $d$ over projections of rank at most $k$ gives the
Kolmogorov width $d_k(T)$. But a large radius need not make estimation
difficult. We use both $d$ and the minimax risk $m$ of the original
problem. The link is a bound on the local entropy of $QT$: for
$t\geq C\sqrt m$, the part of $QT$ in any ball of radius $t$ can be
covered by $\exp(C'm)$ balls of radius $t/4$ (Lemma~\ref{lem:covering}).

\emph{Sparse aggregation for balancing projection and nearest neighbor.}
For the nearest neighbor fit to err by more than $r$, some displacement
$z\in Q(T-\mu)$ of length $r$ must satisfy $2\ip{g}{z}\geq r^2$.
Indeed, by convexity we can move from the truth toward the fit until
we reach distance $r$. We therefore compare $r^2$ with the local
Gaussian width, the expected maximum of $\ip{g}{z}$ over feasible
displacements of length at most $r$.

An average of $j$ independent draws from the vertices of $Q(T-\mu)$
with mean $z$ approximates $z$ with mean squared error at most $4d^2/j$.
Thus for $r\leq d$ we use $j\asymp d^2/r^2$ vertices
(Lemma~\ref{lem:averages}). Counting all $\exp(O(j\log p))$ possible
supports at radius $r$ gives the old bound
$r\sqrt{j\log p}\asymp d\sqrt{\log p}$.
Instead, we keep $j$ fixed and use the projected entropy bound to
cover the sparse approximations at successively halved radii down to
order $\sqrt m$. The centers contribute $O(r\sqrt m)$ to the width.
Only the differences from the final centers incur the full cost of
searching over supports, now at distance $O(\sqrt m)$. Thus for
$r\gtrsim\sqrt m$ the first contribution is already $O(r^2)$, and
balancing the second against $r^2$ gives
\[
 r^2\asymp\sqrt{mj\log p}\asymp\frac{d\sqrt{m\log p}}{r},
 \qquad r^2\asymp(md^2\log p)^{1/3}.
\]
This gives the sharper PNN bound $R_P\leq k+C(md^2\log p)^{1/3}$
(Lemmas~\ref{lem:width} and~\ref{lem:projected-risk}).

Increasing $k$ costs more in variance but can reduce $d$. To see by
how much, use sparse averages in the opposite direction. Choose $k$
columns that form a simplex of maximum volume with the origin.
Every column is at distance at least $d_{k-1}(T)$ from the span of
the other $k-1$. Averaging $u$ of these columns gives a choice of
supports with log cardinality of order $u\log(ek/u)$ for $u\ll k$.
Lemma~\ref{lem:kolmogorov} turns these choices into the lower bound
\[
 m\gtrsim\min\{u\log(ek/u),\,d_{k-1}(T)^2/u\}.
\]
For $k/m$ large, taking $u=\lceil Cm/\log(k/m)\rceil$ with $C$
sufficiently large rules out the first term. This gives
$d_{k-1}(T)^2\lesssim m+m^2/\log(k/m)$. Using the
diameter bound when the first term dominates and the cube-root bound
otherwise gives the tradeoff
\[
 \Rpnn(T,1)\lesssim k+m\left(\frac{\log p}{\log(k/m)}\right)^{1/3}.
\]
Balancing the two terms gives $(k/m)^3\log(k/m)\asymp\log p$, hence
$k/m\asymp(\log p/\log\log p)^{1/3}$.

\emph{From one long axis to many spikes for lower bound construction.}
Our lower bound extends the idea of Zhang~\cite{zhang}, Lemma~7 and
Section~6.1. In that example, nearest neighbor on an ellipsoid loses
much of the signal along one long axis to fit noise in the many short
directions. A PNN can avoid this loss by copying the long coordinate
at a cost of one.

For large $p$, let $b=\lfloor\log_2(p/2)\rfloor$ be the cube dimension
and $D=\lfloor(b^2\log b)^{1/3}\rfloor$ the number of spike directions.
We replace the long axis by the $\ell_1$-ball $\sqrt D\,B_1^D$ and
take its convex hull with a cube in an orthogonal $b$-dimensional
subspace. The $2D$ vertices of the $\ell_1$-ball are the
spikes. Copying all $D$ spike coordinates costs $D$, whereas fitting
the $\ell_1$-ball separately costs only $O(\sqrt{D\log D})$.

Copying fewer directions does not help the PNN. At rank $k<D$ some
spike retains squared length at least $D-k$ after projection. Take
that spike as the true mean. With cube radius $\rho=AD/\sqrt b$ for
large $A$, a corner matching the noise gains order $\rho\sqrt b=AD$
in the fitting criterion. The fit sacrifices the spike to obtain this
gain. Thus the PNN pays at least $k+(D-k)-o(D)$, even if the
projection mixes the two blocks (Section~\ref{sec:spikepnn}).

By contrast, fitting the spikes separately and ignoring the cube costs
only $O(\sqrt{D\log D}+D^2/b)$. Our choice of $D$ balances these
terms and gives a risk ratio of order
$b/D\asymp(\log p/\log\log p)^{1/3}$.

\emph{Extension to $0<q<1$.}
The coefficient constraint $\sum_i|a_i|^q\leq1$ replaces convexity
in the covering argument. Keeping the large coefficients and sampling
the rest reduces the squared approximation error to order
$d^2j^{-\nu}$, where $\nu=2/q-1$. In the minimax lower bound,
weighting $u$ columns by $u^{-1/q}$ instead of $1/u$ changes the
squared separation scale from $d_{k-1}(T)^2/u$ to
$d_{k-1}(T)^2u^{-\nu}$. The balance becomes
$(k/m)^{2+1/\nu}\log(k/m)\asymp_q\log p$, replacing $1/3$ by
$(2-q)/(4-q)$. For the lower bound, the $\ell_q$-hull still contains
all the spikes and corners. We choose $D$ as in (\ref{eq:parameters})
to balance the cost of fitting the spike block, now
$O_q(D^{q/2}(\log D)^{1-q/2})$, against the same $D^2/b$.

\subsection{Related work}\label{sec:prior}
Much of the work on sparse linear regression concerns conditions on
the design matrix under which one can obtain matching upper and lower
bounds on the risk; see, for example, Raskutti, Wainwright and
Yu~\cite{raskutti}. Our starting point is the comparison for each
individual design in Zhang~\cite{zhang}. With unit noise,
Corollary~10 and Theorem~11 of that paper give for $K=XB_q^p$
\[
 \Rpnn\lesssim_q\min_k\{k+d_k^q(\log p)^{1-q/2}\},\qquad
 R^*\gtrsim_q\max_{k\geq1}\min\{k,k^{1-2/q}d_k^2\},
\]
where $d_k$ is the Kolmogorov width. These bounds yield an
$O_q((\log p)^{1-q/2})$ approximation. Using the subspace approximation of
Varadarajan et al.~\cite{varadarajan}, Theorem~2 of \cite{zhang} gives
a polynomial time $O_q(\log p)$ approximation of the minimax risk
and, at $q=1$, a randomized estimator with that guarantee. The results
of Javanmard and Zhang~\cite{javanmard} for symmetric polytopes are
in terms of the number of defining hyperplanes, which can be very
different from the number of vertices.

Gordon, Litvak, Mendelson and Pajor~\cite{gordon} estimated Gaussian
widths of intersections of balls, including the $\ell_1$ ball
intersected with a Euclidean ball of radius $r$. In fixed-design
regression, Raskutti, Wainwright and Yu~\cite{raskutti} bounded a
Gaussian supremum over an $\ell_q$-hull restricted in prediction
norm for $0<q<1$; see
\href{https://arxiv.org/pdf/0910.2042v1\#page=22}{Lemma~7 of the preprint}.
Zhang~\cite{zhang}, Section~6.2, Lemmas~14--16, already uses such
localized suprema in the analysis of the nearest neighbor estimator.

Wang et al.~\cite{wang},
\href{https://arxiv.org/pdf/1108.1961v4\#page=13}{Theorem~1},
give metric entropy and sparse approximation bounds for $\ell_q$-hulls;
see also Gao, Ing and Yang~\cite{gao}. In their minimax lower bounds,
Wang et al. use
\href{https://arxiv.org/pdf/1108.1961v4\#page=52}{local metric entropy},
the logarithm of a packing number in a ball. In contrast, the local
Gaussian width is the expected supremum of a Gaussian linear
functional over the localized set. Lemma~\ref{lem:averages} uses the
construction in their proof of Theorem~1(ii): retain the large
coefficients and sample the remaining ones.

For convex least squares, Chatterjee~\cite{chatterjee},
\href{https://arxiv.org/pdf/1402.0830v4\#page=3}{Theorem~1.1},
proved concentration of the estimation error about a deterministic
radius. At unit noise this radius maximizes the Gaussian width
localized at the true mean, less half the squared radius.
Bellec~\cite{bellec18}, Theorem~2.3, instead localized at a comparison
point to obtain a sharp oracle inequality. For the convex hull of finitely many points,
Bellec~\cite{bellec19}, Proposition~1, gave an explicit local width
bound by refining Maurey's empirical method (see Pisier~\cite{pisier}).

Our improvement comes \emph{after} the sparse reduction. The original
minimax risk controls how many balls cover the projected approximants.
Only differences between nearby points incur the full cost of searching
over supports. Section~\ref{sec:local} compares our bound with Bellec's at $q=1$.

Neykov~\cite{neykov} and Prasadan and Neykov~\cite{robust} use local
metric entropy in minimax estimation over convex and star-shaped sets.
Prasadan and Neykov~\cite{lse} study the optimality of least squares.
For the use of local entropy to bound the difference of global packing
entropies at two scales, see Yang and Barron~\cite{yang-barron},
Section~7, Lemma~3, and Pathak and Zhivotovskiy~\cite{pathak},
Lemma~5.2, (46). Our estimator need not construct the covers used in
the analysis. A different
computational setting, involving type-2 bodies and oracle access, is
considered in \cite{type2}. In this paper the list of points is part of
the input and can be exponentially long in $n$.

Our minimax lower bound starts with the same simplex as
Section~6.3 of~\cite{zhang}, but does not require restricted
invertibility. Remark~\ref{rem:harmonic} notes a connection with
$A$-optimal design. To analyze greedy selection, we normalize each
greedy direction by its pivot length and apply the determinant
inequality of DeVore, Petrova and Wojtaszczyk~\cite{devore},
\href{https://arxiv.org/pdf/1204.2290\#page=3}{Lemma~2.1}.

Sections~\ref{sec:prelim} and~\ref{sec:pnn} develop the two width
bounds. We give the greedy algorithm in Section~\ref{sec:algorithms} and
the lower bound construction in Section~\ref{sec:lowerbound}.
Section~\ref{sec:proofs} contains the proofs of the lemmas and theorems.

\section{Preliminaries}\label{sec:prelim}
We use the normalization in (\ref{eq:scales}). Write $B(z,t)$ for the
closed $\ell_2$ ball of radius $t$ centered at $z$. For bounded $D$ and
$t>0$, the \emph{covering number} $M(D,t)$ is the minimum number of
such balls covering $D$. Their centers need not belong to $D$.
Choosing successive centers in the uncovered part of $D$ gives a cover
with centers more than $t$ apart. Conversely, $J$ points of $D$ more
than $2t$ apart imply $M(D,t)\geq J$.

\subsection{Centering the parameter set}\label{sec:center}
For a convex set we can translate the true mean to zero and still
contract every error toward zero. For $q<1$ the translate $T-\mu$
need not be star-shaped about zero. To analyze the risk at $\mu\in T$, put
\begin{equation}\label{eq:center}
 T_\mu=\begin{cases}
 T-\mu,&q=1,\\
 T,&0<q<1.
 \end{cases}
 \qquad \kappa=2^{1/q}.
\end{equation}
In both cases $T_0=T$, $T_\mu$ is a translate of $T$ containing
zero, and
\begin{equation}\label{eq:budget}
 \begin{split}
 T-\mu&\subset\kappa T_\mu,\\
 w_i\in T_\mu,\quad a_i\geq0,\quad\sum_i a_i^q\leq1
 &\quad\Longrightarrow\quad\sum_i a_i w_i\in T_\mu .
 \end{split}
\end{equation}
For $q=1$ both assertions follow from convexity, without symmetry.
For $q<1$, $T-T\subset 2^{1/q}T$ by the inequality
$|s+t|^q\leq|s|^q+|t|^q$. To see the second assertion, represent
each $w_i$ by a coefficient vector in $B_q^p$ and apply the same
inequality coordinate by coordinate. In particular $T_\mu$ is
star-shaped about zero. The two properties in (\ref{eq:budget}) are
preserved by linear maps.

Let $\xi_1,\ldots,\xi_N$ list the $v_i$ in the polytope problem and
the signed columns $\pm v_i$ in the regression problem, so $N=p$ or
$2p$, respectively. Then
\[
 T=\left\{\sum_{i=1}^N a_i\xi_i:a_i\geq0,\ \sum_i a_i^q\leq1\right\}.
\]
In the regression case, split each coefficient into its positive and
negative parts for one inclusion and combine opposite signs for the
other. For a polytope the unused weight may be assigned to zero
since zero belongs to the hull. Replacing $\xi_i$ by $\xi_i-\mu$
when $q=1$, and leaving them unchanged otherwise, gives the same
representation for $T_\mu$.

\subsection{Local covering numbers}\label{sec:covering}
Put $\rho_0=\Delta(0)$. Since $T$ contains a segment from zero to a
point at distance $\rho_0$, it contains two points at distance
$t=\min\{1,\rho_0\}$. The relative
entropy between their observation distributions is $t^2/2$, so their
total variation distance is at most $t/2$. With equal prior probabilities
the error probability of any test is bounded away from zero. Deciding
in favor of the point closer to an estimate, we see that a mistake
implies squared error at least $t^2/4$. Hence
\begin{equation}\label{eq:small}
 m\gtrsim\min\{1,\rho_0^2\}.
\end{equation}
If $m=0$, $T$ consists of the origin alone and we take $P=0$. In the
following we assume $m>0$.

\begin{lemma}[Local covering under linear contractions]\label{lem:covering}
Let $A:\R^n\to\R^\ell$ be a linear contraction, that is, a linear map
of operator norm at most one. For $t\geq r_0=C_q\sqrt m$ with $C_q$
sufficiently large and every $z$ such that $AT\cap B(z,t)\ne\varnothing$,
\begin{equation}\label{eq:covering}
 \log M(AT\cap B(z,t),t/4)\lesssim_q m.
\end{equation}
\end{lemma}

Every orthogonal projection is a linear contraction. In particular,
for $Q=I-P$ we have $\norm{Qx}^2=\norm{x}^2-\norm{Px}^2\leq\norm{x}^2$.
Thus (\ref{eq:covering}) applies to $QT$ regardless of the dimension
of the range of $Q$, with $m$ still the minimax risk before projection.

For a projection, the preimage of a ball is a cylinder. To handle
its extent along the kernel, we use the product bound of Litvak,
Milman, Pajor and Tomczak-Jaegermann~\cite{litvak},
\href{https://www.math.ualberta.ca/~alexandr/papers/lmptnewrev.pdf\#page=7}{Theorem~4.1}.
Their bound pairs a projection with a section by its kernel.
Applying it to the graph of $A$ lets us use a set with small image
in place of a kernel section (Section~\ref{pf:covering}). For a related
product bound at two scales see Artstein, Milman and Szarek~\cite{artstein},
\href{https://annals.math.princeton.edu/wp-content/uploads/annals-v159-n3-p07.pdf\#page=9}{Lemma~10}.

Since $z$ is arbitrary,
(\ref{eq:covering}) also holds for translates of $AT$, including $AT_\mu$.

We will need centers in the set being covered. For any subset of
$AT_\mu\cap B(z,t)$, discard the balls in (\ref{eq:covering}) that miss
the subset and move each remaining center to a point of the subset
in that ball. By the triangle inequality, balls of radius $t/2$ about
the new centers cover the subset.

Now let $D\subseteq AT_\mu\cap B(z,R)$ and $r_0\leq u\leq R$.
Apply this construction first to $D$ and then to its intersection
with each new ball of radius greater than $u$. After
$\max\{1,\lceil\log_2(R/u)\rceil\}$ steps the radii are at most $u$.
Each step uses (\ref{eq:covering}) at a radius at least $r_0$. Thus
at most $\exp(C_qm\log(2R/u))$ balls of radius $u$ centered in $D$
suffice to cover $D$.

\subsection{Sparse approximation and empirical averages}\label{sec:averages}
Fix $P$ of rank $k$ and $\mu\in T$. Define
\begin{equation}\label{eq:local}
 S_\mu=QT_\mu,\qquad
 W_r(g)=\sup_{z\in S_\mu\cap B(0,r)}\ip{g}{z}.
\end{equation}
Recall from Section~\ref{sec:center} that the list $\xi_1,\ldots,\xi_N$
has $N=p$ points for a polytope and $N=2p$ signed columns for regression.
Write $u_i=Q(\xi_i-\mu)$ at $q=1$ and $u_i=Q\xi_i$ at $q<1$.
Then $S_\mu$ consists of sums
$\sum_i a_i u_i$ with $a_i\geq0$ and $\sum_i a_i^q\leq1$. Its
linear span is $\lin QT$, since $T$ and its translate $T_\mu$
both contain zero. Also $\norm{u_i}\leq2d$. The set $S_\mu$ is used
only in the proof. The estimator fits over $QT$ for every $\mu$.
Assume $d>0$ since otherwise the residual error is zero.

The local Gaussian width is $\E W_r$. At $q=1$, applying
\href{https://arxiv.org/pdf/1705.10696v2\#page=2}{Proposition~1}
of Bellec~\cite{bellec19} to $S_\mu/(2d)$ gives, for $0<r\leq2d$,
\begin{equation}\label{eq:bellec}
 \E W_r\lesssim\min\{r\sqrt{n-k},\,d\sqrt{\log(e+pr^2/d^2)}\}.
\end{equation}
To bring the minimax risk into the bound, we keep track of the
positions of the sparse approximants. For $J\subseteq\{1,\ldots,N\}$
write $U_J=\lin\{u_i:i\in J\}$. For $0<q\leq1$ and $r>0$ put
\begin{equation}\label{eq:list}
 j=\left\lceil(d^2/r^2)^{1/\nu}\right\rceil,\qquad
 F=S_\mu\cap B(0,r)\cap\bigcup_{|J|\leq 2j}U_J.
\end{equation}
Thus $F$ consists of feasible points of norm at most $r$ lying in
spans of at most $2j$ generators. It need not be finite.
The proof in Section~\ref{pf:averages} combines localization in
prediction norm as in Raskutti, Wainwright and Yu~\cite{raskutti}
with the sparse sampling argument of Wang et al.~\cite{wang} to
reduce the supremum in (\ref{eq:local}) to $F$.

\begin{lemma}\label{lem:averages}
For any $g$ and $r>0$,
\[
 W_r(g)\lesssim_q\sup_{v\in F}|\ip{g}{v}|.
\]
\end{lemma}

\section{Projected nearest neighbor estimator}\label{sec:pnn}
For fixed $P$, orthogonality splits the risk of $H_P$ into the variance
$k\sigma^2$ on the copied subspace and the risk of fitting $QK$.
Lemma~\ref{lem:projected-risk} bounds the latter using the radius after
projection and the minimax risk before projection.
Lemma~\ref{lem:kolmogorov} then controls the radius attainable at a
given rank.

\subsection{Local Gaussian width and nearest neighbor risk}\label{sec:local}
Recall that $\nu=2/q-1$ and $j=\lceil(d^2/r^2)^{1/\nu}\rceil$.
Put
\begin{equation}\label{eq:count}
 L_j=\log\biggl[2\binom{p+j-1}{j}\biggr].
\end{equation}
Here $p$ counts the original points or columns. As shown in
(\ref{eq:spans}), $L_j$ bounds the cost of searching over supports
up to a constant factor, whether $N=p$ or $N=2p$.

\begin{lemma}\label{lem:width}
With the notation of (\ref{eq:local}), (\ref{eq:list}) and (\ref{eq:count}), for every
$\mu\in T$, $P$ of rank $k$ with $d>0$, and $r>0$,
\begin{equation}\label{eq:width}
 (\E W_r^2)^{1/2}\lesssim_q
 \min\{r\sqrt{n-k},\,r\sqrt{L_j},\,\sqrt m(r+\sqrt{L_j})\}.
\end{equation}
\end{lemma}

For $r\leq d$, the binomial estimate $L_j\lesssim j\log(e+p/j)$
(see \cite{bellec19}, \href{https://arxiv.org/pdf/1705.10696v2\#page=6}{(12)})
and $j\asymp(d/r)^{2/\nu}$ give
\[
 \E W_r\lesssim_q r\sqrt m+
    \sqrt m\,(d/r)^{1/\nu}\sqrt{\log\bigl(e+p(r/d)^{2/\nu}\bigr)}.
\]
At $q=1$ the second term is the logarithmic term of
(\ref{eq:bellec}) multiplied by $\sqrt m/r$. When $r$ is large
compared with $\sqrt m$, the first term is small compared with $r^2$.
For Theorem~\ref{th:upper} it suffices to use $L_j\lesssim j\log p$,
by counting ordered samples. The proof in Section~\ref{pf:width}
keeps $j$ fixed at resolution $r$ while refining the cover of $F$.

\begin{lemma}[Nearest neighbor risk on $QK$]\label{lem:projected-risk}
In either model of Section~\ref{sec:model}, fix an orthogonal projection
$P$ of rank $k$ and put $Q=I-P$. The nearest neighbor fit
$\widehat\eta=\Pi_{QK}(QY)$ satisfies, with $\alpha=(2-q)/(4-q)$,
\begin{equation}\label{eq:projected-risk}
 \sup_{\theta\in K}\E_\theta\norm{\widehat\eta-Q\theta}^2
 \lesssim_q (d\sigma)^{2q/(4-q)}\bigl(R^*(K,\sigma)\log p\cdot\sigma^2\bigr)^\alpha.
\end{equation}
The risk is also $\lesssim_q\min\{(n-k)\sigma^2,(d\sigma)^2,(d\sigma)^q(\log p\cdot\sigma^2)^{1-q/2}\}$.
\end{lemma}

At $q=1$, (\ref{eq:projected-risk}) gives the cube-root bound
$\bigl((d\sigma)^2R^*(K,\sigma)\log p\cdot\sigma^2\bigr)^{1/3}$. In Section~\ref{pf:projected-risk}
we derive the risk bound from Lemma~\ref{lem:width} by balancing the
local Gaussian width against the squared error.

\subsection{A minimax lower bound by sparse aggregation}\label{sec:kolmogorov}
In Lemma~\ref{lem:averages} an aggregate of $O(j)$ columns gave
squared approximation error of order at most $d^2j^{-\nu}$. Here
we start with the maximum-volume simplex of Zhang~\cite{zhang},
Lemma~19, and vary the support of the aggregate. The same power
$u^{-\nu}$ now governs the squared separation of signals formed
from $u$ columns.

\begin{lemma}[Kolmogorov width lower bound]\label{lem:kolmogorov}
Let $d_j(T)$ be as in (\ref{eq:kolmogorov}) and $\nu=2/q-1$.
For all integers $1\leq u\leq k$,
\begin{equation}\label{eq:sparse}
 m\gtrsim_q\min\{u\log(ek/u),\,d_{k-1}(T)^2u^{-\nu}\}.
\end{equation}
Consequently, for $k\geq C_qm$ with $C_q$ sufficiently large,
\begin{equation}\label{eq:kolmogorov-bound}
 d_{k-1}(T)^2\lesssim_q m\left[1+
                 \left(\frac{m}{\log(k/m)}\right)^\nu\right].
\end{equation}
\end{lemma}

For $K=XB_q^p$ and $k\geq2$, the case $u\asymp k$
already follows from \cite[Theorem~11]{zhang} at rank $k-1$.
The gain comes from allowing $u\ll k$.
For example, take $T=\sqrt p\,B_q^p$. Then $p-j\leq d_j(T)^2\leq p$
for $j<p$, by averaging the squared residuals of the coordinate spikes.
The bound in \cite[Theorem~11]{zhang} is of order $p^{q/2}$.
Taking $k=\lfloor p/2\rfloor$ and $u=\lfloor(p/\log p)^{q/2}\rfloor$
in (\ref{eq:sparse}) gives order $p^{q/2}(\log p)^{1-q/2}$, matching
\cite[Proposition~9]{zhang}. At $q=1$ the gain is of order
$\sqrt{\log p}$, as suggested in \cite[Remark~3]{zhang}.

Section~\ref{pf:kolmogorov} gives the proof, followed by a
\hyperref[rem:harmonic]{remark on the harmonic mean of squared singular values}.

\subsection{A projection for the analysis}\label{sec:rank}
Suppose that $\rho_0>1$, so that $m\gtrsim1$ by (\ref{eq:small}).
The calculation in Section~\ref{sec:intuition} suggests a target rank
\begin{equation}\label{eq:rank}
 k_*=\left\lceil A_q m
       \left(\frac{\log p}{\log\log p}\right)^{(2-q)/(4-q)}\right\rceil
\end{equation}
for $A_q$ sufficiently large. By compactness, some projection $P_*$
of rank at most $k_*-1$ attains $d_{k_*-1}(T)$. Since
$\log(k_*/m)\gtrsim_q\log\log p$, Lemma~\ref{lem:kolmogorov} gives
\begin{equation}\label{eq:oracle}
 d_*^2=\Delta(P_*)^2\lesssim_q m+\frac{m^{\nu+1}}{(\log\log p)^\nu}.
\end{equation}
The same bound is attainable by a span of at most $k_*-1$ columns.
Indeed, each height of the maximum-volume simplex is the radius left
by the span of the other columns. Thus the proof of
Lemma~\ref{lem:kolmogorov} works even if the infimum in
(\ref{eq:kolmogorov}) is restricted to column spans.

We use $P_*$ in the proofs of both the PNN bound and the bound for
ordinary nearest neighbor. Neither $k_*$ nor $P_*$ is needed by the
algorithm.

\begin{remark}\label{rem:refinement}
To see that (\ref{eq:refined}) can give a substantial improvement
before choosing any projection, take $P=0$, $\sigma=1$ and the
design with columns $x_i=\sqrt{\log p}\,e_0+e_i$, $1\leq i\leq p$,
where the $e_i$ are orthonormal. Then $d^2=1+\log p$. Estimating
coordinate zero by its observation and the others by zero costs at
most two, since the remaining coordinates have $\ell_1$ norm at most
one. Thus $m\lesssim1$, and the last term in (\ref{eq:refined})
bounds the risk of the ordinary nearest neighbor estimator by
$O_q((\log p)^{2/(4-q)})$ instead of $O(\log p)$. At $q=1$ the
exponent is $2/3$.
This compares the two upper bounds, not their tightness for this
particular example.
\end{remark}

\section{A greedy algorithm}\label{sec:algorithms}

Computing Kolmogorov width is NP-hard. In~\cite{zhang},
it uses an approximate algorithm with an additional $O(\sqrt{\log p})$
loss. Here we show that a simple greedy algorithm which incrementally builds a subspace by selecting the columns farthest
from the current span works, and it achieves the same order of approximation
as the Kolmogorov width.

\subsection{Selecting the subspace}\label{sec:selection}
Algorithm~\ref{alg:pnn} starts with the zero subspace. We find the
column $v_i$ farthest from the current span. If its distance in noise
units is at most one at rank zero or $\sqrt k$ at rank $k\geq1$, we
keep the span. Otherwise we add that column and repeat. The exception
is a failed test at $k_{\max}$: we discard the span and use ordinary
nearest neighbor on $K$.

\begin{algorithm}[!htb]
\caption{Greedy choice of the projection for PNN}\label{alg:pnn}
\begin{algorithmic}[1]
 \REQUIRE $x_1,\ldots,x_p$, $q$ and $\sigma$; take $x_0$ as in Section~\ref{sec:model}.
 \ENSURE A projection $P$ for use in (\ref{eq:pnn}).
 \STATE Set $P_0=0$, $w_i=(x_i-x_0)/\sigma$ for all $i$ and $k_{\max}$ as in (\ref{eq:cutoff}).
 \FOR{$k=0,\ldots,k_{\max}$}
   \STATE Let $u=w_j$ for the least $j$ maximizing $\norm{w_j}^2$.
   \STATE \textbf{if} $\norm u^2\leq\max\{1,k\}$ \textbf{then return} $P_k$.
   \STATE \textbf{if} $k=k_{\max}$ \textbf{then return} $0$.
   \STATE Set $P_{k+1}=P_k+uu^\top/\norm u^2$.
   \STATE Replace each $w_i$ by $w_i-u\ip{u}{w_i}/\norm u^2$.
 \ENDFOR
\end{algorithmic}
\end{algorithm}

Each new direction $u$ is the longest residual $w_i=(I-P_k)v_i$.
We subtract from each residual its projection onto $u$. Storing
these orthogonal directions suffices. Only the cutoff depends on $q$.

\subsection{Choice of the cutoff}\label{sec:stopping}
Suppose $\rho_0>1$. If $k_*\leq k_{\max}$, the test must succeed by
rank $k_*$. The key is to compare the greedy radius at $k_*$ with
the Kolmogorov width at a smaller rank.

\begin{lemma}[Greedy radius]\label{lem:greedy}
Let $\Delta_k$ be the radius after $k$ greedy selections, ignoring
the stopping rule and setting $\Delta_k=0$ if the span is exhausted.
For integers $0<r<k$ with $r\log(ek)\leq k$,
\begin{equation}\label{eq:qr}
 \Delta_k\lesssim d_r(T).
\end{equation}
\end{lemma}

At $k=k_*\leq k_{\max}$ take $r=\lfloor k_*/\log(e k_*)\rfloor$.
This reduction in rank costs little: in (\ref{eq:kolmogorov-bound})
the rank enters only through a logarithm. For large $p$,
$\log((r+1)/m)$ is still of order $\log\log p$, so
Lemma~\ref{lem:kolmogorov} gives the same bound on $\Delta_{k_*}^2$
as (\ref{eq:oracle}) gives on $d_*^2$.

Now suppose that $k_*>k_{\max}$. Any successful test already gives
the desired bound. If all tests fail, the following estimate justifies
returning to ordinary nearest neighbor.

\begin{lemma}\label{lem:ordinary}
For either model of Section~\ref{sec:model}, the ordinary nearest
neighbor estimator $H_0(Y)=\Pi_K(Y)$ satisfies
\begin{equation}\label{eq:ordinary}
 \frac{R_0}{\sigma^2}\lesssim_q
 m\left(\frac{\log p}{\log\log p}\right)^{(2-q)/(4-q)}
       +\sqrt{m\log p}.
\end{equation}
\end{lemma}

The first term in (\ref{eq:ordinary}) is of the desired order.
The second explains the choice of cutoff: by (\ref{eq:cutoff}) and
(\ref{eq:rank}),
\begin{equation}\label{eq:balance}
 m\log p\asymp_q k_* k_{\max}.
\end{equation}
Thus failure of all the tests implies $k_*>k_{\max}$ and hence
$m\gtrsim_q k_{\max}^2/\log p$. In this case $\sqrt{m\log p}\lesssim_q k_*$.
In Section~\ref{pf:ordinary} we use $P_*$ only to split the noise
into two parts, not to compute the fit.

\subsection{Nearest neighbor computation}\label{sec:fit}
Given $P$ from Algorithm~\ref{alg:pnn}, evaluate $H_P(Y)$ as in
(\ref{eq:pnn}). This is the only step involving the observation.
For $q<1$ the residual computation is
\[
 \min_{\sum_i|\beta_i|^q\leq1}
     \left\|Qy-\sum_i\beta_i Qv_i\right\|^2 .
\]
The constraint is generally nonconvex. Theorem~\ref{th:algorithm}
does not give a polynomial time implementation of this step.

At $q=1$ use the entire list $\xi_1,\ldots,\xi_N$ of
Section~\ref{sec:center}. With $W=[Q\xi_1,\ldots,Q\xi_N]$ it
suffices to solve the convex quadratic program
\begin{equation}\label{eq:qp}
 \min_{\lambda_i\geq0,\,\sum_i\lambda_i=1}\norm{Qy-W\lambda}^2.
\end{equation}
If $\widehat\lambda$ is a solution, the estimate in the original
coordinates is $x_0+(Py+W\widehat\lambda)\sigma$. Although the
minimizer need not be unique, $W\widehat\lambda$ is unique. For
rational input (\ref{eq:qp}) can be solved in polynomial time
\cite{kozlov}. Since a Gaussian observation need not have a finite
representation, we also give, in Section~\ref{pf:algorithm}, a bound
on the number of arithmetic operations sufficient for an approximate
solution. We distinguish this approximation from the exact estimator
in (\ref{eq:pnn}).

\begin{remark}
One need not divide the given points by $\sigma$ in implementing
Algorithm~\ref{alg:pnn}. If the centered points are used, the test
becomes $\norm u^2\leq\max\{1,k\}\sigma^2$.
\end{remark}

\section{Lower bound construction}\label{sec:lowerbound}
For the example in Theorem~\ref{th:lower}, fix $0<q\leq1$, take $p$
sufficiently large and set $\sigma=1$. Put
\begin{equation}\label{eq:parameters}
 \begin{aligned}
 b&=\lfloor\log_2(p/2)\rfloor, & D&=\left\lfloor b^{2/(4-q)}(\log b)^{(2-q)/(4-q)}\right\rfloor,\\
 R&=\sqrt D, & \rho&=AD/\sqrt b,
 \end{aligned}
\end{equation}
where $A$ is a sufficiently large absolute constant. At $q=1$,
$D=\lfloor(b^2\log b)^{1/3}\rfloor$. For every fixed $q$ we have
$D=o(b)$ and $\rho=o(R)$.

Consider the following two sets in $\R^{D+b}=\R^D\times\R^b$:
\begin{equation}\label{eq:body}
 S=RB_1^D\times\{0\},\qquad
 U=\{0\}\times\frac{\rho}{\sqrt b}[-1,1]^b.
\end{equation}
The polytope $\conv(S\cup U)$ is full-dimensional and centrally
symmetric with $2D+2^b$ vertices. We call the $2D$ vertices of $S$
the spikes and the $2^b$ vertices of $U$ the corners.

Since $2^b\leq p/2$ and $D=o(b)$, we have $2D+2^b\leq p$ for large
$p$. Take one vertex from each antipodal pair as a column of $X$ and
add zero columns to obtain $p$ columns. Then $K=XB_q^p$ contains all
the spikes and corners and is contained in $\conv(S\cup U)$, with
equality at $q=1$.

\subsection{Blockwise nearest neighbor estimation}\label{sec:spikefit}
Write $v=(v^{(1)},v^{(2)})\in\R^D\times\R^b$ and let
$K_i=\{v^{(i)}:v\in K\}$. Then $K_1=RB_q^D$ and
$K_2\subseteq[-\delta,\delta]^b$, where $\delta=\rho/\sqrt b$.
The set $K_2$ contains every corner and equals the cube at $q=1$.

Fit a nearest neighbor on each block and concatenate the estimates,
or more simply, fit the first block and set the second to zero:
\begin{equation}\label{eq:spikefit}
 \begin{aligned}
 M_\times(Y)&=\bigl(\Pi_{K_1}(Y^{(1)}),\Pi_{K_2}(Y^{(2)})\bigr),\\
 M(Y)&=\bigl(\Pi_{K_1}(Y^{(1)}),0\bigr).
 \end{aligned}
\end{equation}
Since squared distances add, these are nearest neighbor estimators
on $K_1\times K_2$ and $K_1\times\{0\}$, respectively. The product
allows each block to use the entire $\ell_q$ budget, so $M_\times$
need not belong to $K$. Both rules attain the minimax rate:
\begin{equation}\label{eq:benchmark}
 R_{M_\times}(K,1)\asymp_q R_M(K,1)\asymp_q R^*(K,1)
 \asymp_q D^2/b.
\end{equation}
The first block has only $D$ columns rather than $p$, so
(\ref{eq:refined}) bounds its risk by $O_q(D^{q/2}(\log D)^{1-q/2})$.
The second block costs at most $\rho^2$ for $M$ and $4\rho^2$ for
$M_\times$. Balancing the two orders gives
$D^{2-q/2}\asymp b(\log D)^{1-q/2}$, as in (\ref{eq:parameters}). Thus
\[
 R^*(K,1)\asymp_q
 (\log p)^{q/(4-q)}(\log\log p)^{2(2-q)/(4-q)}.
\]
At $q=1$ the minimax risk is of order
$(\log p)^{1/3}(\log\log p)^{2/3}$.

Attaining the minimax rate does not mean attaining the leading
constant. Each cube coordinate has magnitude at most $\delta=o(1)$,
so the signs fitted on the second block are determined mostly by
noise. We show in Section~\ref{pf:lower} that
\begin{equation}\label{eq:cubecost}
 R_{M_\times}(K,1)=R_M(K,1)+(1+o(1))\rho^2.
\end{equation}
Since $\rho^2\asymp_q R^*(K,1)$, the risk ratio of $M_\times$ to
the minimax risk stays bounded away from one.

\subsection{The best projected nearest neighbor}\label{sec:spikepnn}
Within the PNN family an asymptotically optimal choice is to project
onto the first $D$ coordinates. Denote this projection by $P_S$.
The estimator copies the first block of $Y$ and fits a nearest point
in the projected set on the second block. It pays $D$ in variance
alone. Since the second block has radius $\rho$, its squared error
is at most $4\rho^2=o(D)$. In fact,
\begin{equation}\label{eq:spikepnn}
 D-o(D)\leq\Rpnn(K,1)\leq R_{P_S}\leq D+4\rho^2=D+o(D).
\end{equation}
Thus even the best PNN incurs a loss by a factor of order
$b/D$ relative to (\ref{eq:benchmark}). At $q=1$ this factor
is of order $(\log p/\log\log p)^{1/3}$.

Why can we not do better by keeping fewer directions? Consider first
$P=0$ and suppose that the true mean is the spike $Re_1$. The nearest
neighbor estimator maximizes $\ip{Y}{z}-\norm z^2/2$ over $z\in K$. At the true
mean this expression is $R^2/2+Rg_1$, where $g_1$ here denotes the
first coordinate of the noise. At the corner whose signs agree with
the noise in the last $b$ coordinates, its expectation is
$\rho\sqrt{2b/\pi}-\rho^2/2$. This explains the choice
$\rho\sqrt b=AR^2$ in (\ref{eq:parameters}). A single corner suffices
to attain this score, but the closer we get to it, the less of the
spike we can retain.

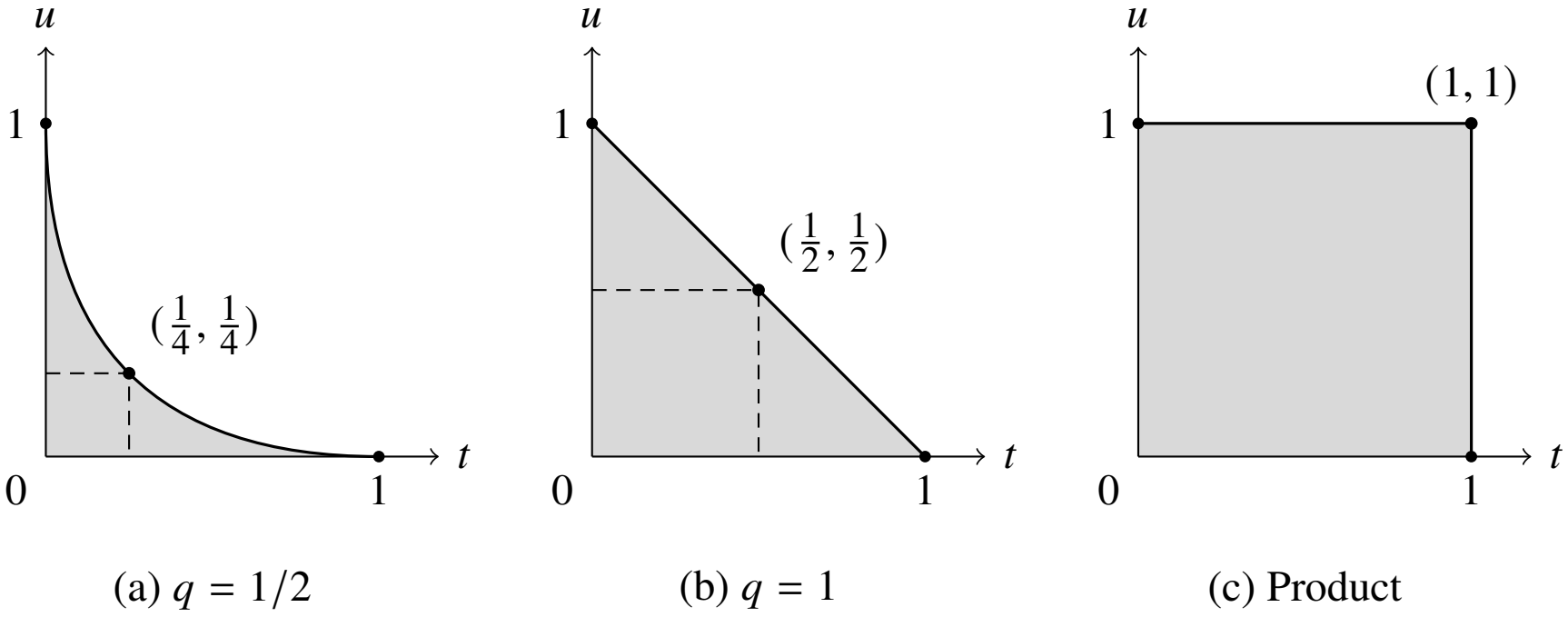
\begin{figure}[tbp]
\centering
\begin{tikzpicture}[x=69pt,y=69pt,font=\small]
  \fill[black!15] (0,0)--(0,1)
    .. controls (0,1/3) and (1/3,0) .. (1,0)--cycle;
  \draw[semithick] (0,1) .. controls (0,1/3) and (1/3,0) .. (1,0);
  \draw[densely dashed] (0,.25)--(.25,.25)--(.25,0);
  \fill (.25,.25) circle (1.3pt) node[above right] {$(\frac14,\frac14)$};
  \node at (.5,-.4) {(a) $q=1/2$};
  \begin{scope}[shift={(1.64,0)}]
    \fill[black!15] (0,0)--(1,0)--(0,1)--cycle;
    \draw[semithick] (0,1)--(1,0);
    \draw[densely dashed] (0,.5)--(.5,.5)--(.5,0);
    \fill (.5,.5) circle (1.3pt) node[above right] {$(\frac12,\frac12)$};
    \node at (.5,-.4) {(b) $q=1$};
  \end{scope}
  \begin{scope}[shift={(3.28,0)}]
    \fill[black!15] (0,0) rectangle (1,1);
    \draw[semithick] (0,1)--(1,1)--(1,0);
    \fill (1,1) circle (1.3pt) node[above] {$(1,1)$};
    \node at (.5,-.4) {(c) Product};
  \end{scope}
  \foreach \offset in {0,1.64,3.28}{
    \begin{scope}[shift={(\offset,0)}]
      \draw[->] (0,0)--(1.18,0) node[right] {$t$};
      \draw[->] (0,0)--(0,1.23) node[above] {$u$};
      \node[below left] at (0,0) {$0$};
      \fill (1,0) circle (1.2pt) node[below] {$1$};
      \fill (0,1) circle (1.2pt) node[left] {$1$};
    \end{scope}}
\end{tikzpicture}
\caption{Feasible weights of a spike and a corner. The largest common
weight in (a) and (b) is $2^{-1/q}$. The product $K_1\times K_2$ used
by $M_\times$ in (c) allows a full fit at the corner without losing
any of the spike.}
\label{fig:hull}
\end{figure}

Indeed, fix a spike $s$ and a corner $w$. For $t,u\geq0$ we have
$ts+uw\in K$ if and only if $t^q+u^q\leq1$. Using the two columns
with suitable signs proves sufficiency. For necessity, the spike
requires a coefficient of absolute value $t$, and the sum of the
absolute coefficients on corners must be at least $u$ by the
triangle inequality. Their $q$th powers therefore sum to at least
$u^q$. Figure~\ref{fig:hull} illustrates this constraint.

For both rules in (\ref{eq:spikefit}) the noise in the cube has no
effect on the fit of the spike. Their total risk is $o(D)$.

The choice $R^2=D$ makes the cost of missing a spike comparable to
that of copying the entire first block. More precisely, a projection of
rank $k<D$ costs $k$ and leaves some spike with squared residual length
at least $D-k$. In Section~\ref{pf:lower} we show that the nearest
neighbor fit loses essentially this entire residual, even if the
projection mixes the two blocks.

\subsection{Suboptimality of principal component projection}\label{sec:pca}
In Section~\ref{sec:spikepnn} even the best PNN is suboptimal.
Here the loss comes from the choice of subspace. A single greedily
chosen direction suffices to attain the minimax rate, whereas
projection onto the leading principal components loses a factor of
order $\sqrt{\log p}$ even with the best choice of rank. Specifically,
let $P_k^{\mathrm{pc}}$ project onto the $k$ leading left singular
vectors of $X$, with $P_0^{\mathrm{pc}}=0$. We give an example with
\[
 R^*(K,1)\asymp\Rpnn(K,1)\asymp1,\qquad
 \min_{0\leq k\leq n}R_{P_k^{\mathrm{pc}}}\asymp\sqrt{\log p}.
\]

Keep $b$ as in (\ref{eq:parameters}), but take $q=1$, $D=1$,
$\rho=1$ and $R^2=c\sqrt b$ in (\ref{eq:body}) for a sufficiently
small absolute $c>0$.
Let $X$ consist of both spikes and all the corners, padded with zero
columns to give $p$ columns, and take $K=XB_1^p$.
Then
\[
 XX^\top=\diag\bigl(2R^2,(2^b/b)I_b\bigr).
\]
For large $b$ the spike direction is the \emph{last} principal
component. Yet a spike is longer than any corner, so
Algorithm~\ref{alg:pnn} selects it first. The residual radius is
$\Delta_1=1$, and the algorithm stops at rank one with risk at most
$1+4\Delta_1^2=5$. Since $R^*(K,1)\gtrsim1$ by (\ref{eq:small}),
this proves the first assertion.

For the second assertion, rank zero gives risk at most $4R^2$ by
the diameter bound. Conversely, if $k\geq\sqrt b$, the variance
alone is at least $\sqrt b$. Otherwise the range of
$P=P_k^{\mathrm{pc}}$ lies entirely in the cube block, regardless
of how ties are broken. Thus $Pe_1=0$ and $Qe_1=e_1$. Let the
mean be the positive spike $Re_1$.
Before projection the support of the cube in direction $Y$
is the sum of $b$ absolute standard normals divided by $\sqrt b$.
Projection changes it by at most $\norm{Pg}=o_{\mathbb P}(\sqrt b)$.
Thus with probability tending to one, the cube support is of order
$\sqrt b$, while the spike support is at most $2R^2=2c\sqrt b$.
As in Section~\ref{pf:lower}, the fit gives weight $O(1/\sqrt b)$
to the spikes and incurs squared error of order at least
$R^2=c\sqrt b\asymp\sqrt{\log p}$.

\section{Proofs}\label{sec:proofs}
We combine the covering estimate of Lemma~\ref{lem:covering} with the
sparse reduction of Lemma~\ref{lem:averages} to bound the local
Gaussian width in Lemma~\ref{lem:width}. Lemma~\ref{lem:projected-risk}
turns this width bound into a risk bound for the fit on $QK$.
Lemma~\ref{lem:kolmogorov} uses sparse aggregates to give the
complementary minimax lower bound.

\subsection{Proof of Lemma \textup{\ref{lem:covering}}}\label{pf:covering}
If $\rho_0\leq1$, then $\diam(AT)\leq2\rho_0\lesssim\sqrt m$ by
(\ref{eq:small}), so one ball of radius $t/4$ suffices for $C_q$
large enough. Otherwise $m\gtrsim1$. Put $c=3^{-1/q}$ and $\delta=c/16$.

For the unprojected bound, take any $v\in T\cap B(a,t)$ and put
$\lambda=r_0/t$. Since $B(a,t)\subseteq B(v,2t)$,
\[
 \lambda(T\cap B(a,t))\subseteq T\cap B(\lambda v,2r_0).
\]
We shrink about zero, not $v$: the ball center moves to $\lambda v\in T$
(Prasadan and Neykov~\cite{robust},
\href{https://arxiv.org/pdf/2412.03832v2\#page=7}{Lemma~1.4}).
By their \href{https://arxiv.org/pdf/2412.03832v2\#page=9}{Lemma~2.1}
with $N=\sigma=1$ and packing parameter $4/\delta$, a $\delta r_0/2$-separated
set on the right has at most $\exp(C'_qm)$ points since $\delta^2r_0^2/32>m$.
A maximal such set gives $M(T\cap B(a,t),\delta t/2)\leq\exp(C'_qm)$
after rescaling.

We use Litvak et al.~\cite{litvak}, Theorem~4.1, in the following form:
for bounded $E,F\subset\R^n$ with $AF\subseteq B(0,r)$,
\begin{equation}\label{eq:lift}
 M(AE,4r)M(F,r)\leq M(E+F,r/2).
\end{equation}
Apply their theorem to $\{(x,Ax):x\in E\}$ and $F\times\{0\}$,
projecting onto the second coordinate. Take weight $1/2$ and both
covering bodies equal to $L=(r/2)B_2^n\times 2rB_2^\ell$.
After canceling the common factor $1/2$, the theorem bounds the
number of translates of $L$ covering the sum from below by the left
side of (\ref{eq:lift}); their two factors even require centers in
the sets. Conversely, if $\norm{x+y-a}\leq r/2$ for $x\in E$, $y\in F$,
then $\norm{Ax-Aa}\leq r/2+\norm{Ay}\leq 3r/2$. Thus each covering
ball for $E+F$ supplies a translate $(a,Aa)+L$ covering the
corresponding points $(x+y,Ax)$, proving (\ref{eq:lift}).

Choose $\mu\in U=T\cap A^{-1}B(z,t)$ and put
$D=T_\mu\cap A^{-1}B(0,t)$. Take $E=c(U-\mu)$ and $F=\delta D$.
Then $E+F\subseteq D$: (\ref{eq:budget}) gives membership in $T_\mu$
since $(c\kappa)^q+\delta^q\leq1$, and the images have norm at most
$(2c+\delta)t\leq t$. Applying (\ref{eq:lift}) with $r=\delta t$ gives
\[
 M(AT\cap B(z,t),t/4)M(D,t)
 \leq M(D,\delta t/2)\leq M(D,t)\exp(C'_qm).
\]
The last inequality applies the first step inside each ball of a
radius-$t$ cover of $D$, since $T_\mu$ is a translate of $T$.
Cancel $M(D,t)>0$ to conclude.\proofend

\subsection{Proof of Lemma \textup{\ref{lem:averages}}}\label{pf:averages}
We use the sampling construction in the
\href{https://arxiv.org/pdf/1108.1961v4\#page=49}{proof of Theorem~1(ii)}
of Wang et al.~\cite{wang}.
Fix $g$ and $x=\sum_i a_i u_i\in S_\mu\cap B(0,r)$, with
$a_i\geq0$ and $\sum_i a_i^q\leq1$. Set $\tau=j^{-1/q}$ and
$I=\{i:a_i>\tau\}$. Then $|I|\leq j$ and
\[
 \sum_{i\notin I}a_i\leq\tau^{1-q}\sum_{i\notin I}a_i^q\leq j\tau.
\]
Keep the terms in $I$. On each of $j$ independent draws choose index
$i\notin I$ with probability $a_i/(j\tau)$ and assign any remaining
probability to a dummy index zero with $u_0=0$. For the sampled
indices $Z=(Z_1,\ldots,Z_j)$ let
\[
 \widetilde x=\sum_{i\in I}a_i u_i+\tau\sum_{\ell=1}^j u_{Z_\ell}.
\]
Write $\E_Z$ for expectation over these draws alone, with $x$ and
$g$ fixed. By construction and independence,
\[
 \E_Z[\widetilde x]=x,\qquad
 \E_Z\norm{\widetilde x-x}^2\leq4j\tau^2d^2
       =4d^2j^{-\nu}\leq4r^2.
\]
The sum of the $q$th powers of the coefficients is at most
$1+j\tau^q=2$, even after combining repeated indices. Thus
$\widetilde x\in\kappa S_\mu$ and it uses at most $2j$ columns.
Taking $\lambda=\max\{\kappa,\norm{\widetilde x}/r\}$, we have
$\widetilde x/\lambda\in F$ and
$\E_Z[\lambda]\leq\kappa+\E_Z\norm{\widetilde x}/r\lesssim_q1$.
Consequently,
\[
 |\ip{g}{x}|\leq\E_Z|\ip{g}{\widetilde x}|
       \leq \E_Z[\lambda]\sup_{v\in F}|\ip{g}{v}|.
\]
The distribution depends on $x$, but $F$ does not. Taking the
supremum over $x$ proves the lemma.\proofend

\subsection{Proof of Lemma \textup{\ref{lem:width}}}\label{pf:width}
For a finite set $G$ of vectors of length at most $v$, the $L^2$ norm of the
largest absolute inner product with $g$ is at most $Cv\sqrt{\log(2|G|)}$.
This follows by integrating the bound
$\min\{1,2|G|\exp(-t^2/(2v^2))\}$ on the probability that the maximum
exceeds $t$. We will apply this observation several times. No
independence between the inner products is required.

Projecting $g$ onto $\lin S_\mu=\lin QT$ gives
$(\E W_r^2)^{1/2}\leq r\sqrt{\dim(\lin QT)}\leq r\sqrt{n-k}$.
For the other two bounds in (\ref{eq:width}), let $P_J$ project onto $U_J$
and put $\Gamma_\ell=\max_{|J|\leq\ell}\norm{P_Jg}$. For $v,w\in F$,
\[
 |\ip{g}{v}|\leq r\Gamma_{2j},\qquad
 |\ip{g}{v-w}|\leq\norm{v-w}\Gamma_{4j}.
\]
Indeed, by (\ref{eq:list}) each point lies in a span of at most $2j$
generators, so the difference lies in a span of at most $4j$.

Set $\ell=\min\{4j,N\}$. It suffices to consider supports of size
exactly $\ell$. For each such support $\norm{P_Jg}^2$ is chi-squared
with at most $\ell$ degrees of freedom. Summing the exponential
moments over the supports gives
$\E\exp(\Gamma_\ell^2/4)\leq 2^{\ell/2}\binom{N}{\ell}$.
By Jensen's inequality and (\ref{eq:count}),
\begin{equation}\label{eq:spans}
 \E\Gamma_{4j}^2=\E\Gamma_\ell^2
       \lesssim\ell\log(eN/\ell)\lesssim L_j.
\end{equation}
Indeed, for $j\leq p$ we have $j\leq\ell\leq4j$ and $N\leq2p$, so
$\ell\log(eN/\ell)\lesssim j\log(ep/j)\lesssim L_j$. The last
inequality follows from $\binom{p+j-1}{j}\geq(1+(p-1)/j)^j$ and
$p\geq2$. For $j>p$, $\ell=N\leq2p$ and $L_j\geq L_p\gtrsim p$.

The supremum over $F$ in Lemma~\ref{lem:averages} is at most
$r\Gamma_{2j}\leq r\Gamma_{4j}$, giving the second term of
(\ref{eq:width}). Recall that $r_0=C_q\sqrt m$ is the threshold in
Lemma~\ref{lem:covering}, where $m=R^*(T,1)=R^*(K,\sigma)/\sigma^2$
and $C_q$ is a sufficiently large constant depending only on $q$.
The radius of $T$ about the origin is $\rho_0=\Delta(0)=\max_i\norm{v_i}$.
If $r\leq r_0$, the second bound implies the third.
If $\rho_0\leq1$, use $2d\Gamma_{2j}$ instead and apply
(\ref{eq:small}). Thus we may assume $r>r_0$ and $m\gtrsim1$.

It is instructive to first cover $F$ by balls of radius $r_0$ with
centers in $F$. Write each point as its center plus the difference
from its center. By the covering estimate following
Lemma~\ref{lem:covering}, with $A=Q$, the logarithm
of the number of centers is $O_q(m\log(2r/r_0))$. Each difference
has length at most $r_0$, so its absolute inner product with $g$
is at most $r_0\Gamma_{4j}$. It follows that
\[
 \E W_r^2\lesssim_q r^2m\log(2r/r_0)+r_0^2 L_j.
\]
This estimate would suffice for the risk bound, since the first term
is $O_q(r^4)$. To remove the logarithm from that term we apply the
usual chaining argument \cite{dudley} to the centers.

Put $\epsilon_i=2^{-i}r$, $J=\lfloor\log_2(r/r_0)\rfloor$ and
$G_0=\{0\}$. For $1\leq i\leq J$, cover $F$ by balls of radius
$\epsilon_i$ with centers $G_i\subseteq F$. Since $\epsilon_i\geq r_0$,
the same estimate gives $\log(2|G_i|)\lesssim_q m\log(2r/\epsilon_i)
\lesssim mi$. The preceding balls cover $F$, so we can attach each
center in $G_i$ to one in $G_{i-1}$ at distance at most $\epsilon_{i-1}$.

Finally attach each point of $F$ to a point of $G_J$ at distance at
most $\epsilon_J<2r_0$. This applies also when $J=0$. Express a
point as the sum of the successive differences along its path to zero.
Apply the finite Gaussian maximum bound at each of the first $J$
levels and (\ref{eq:spans}) to the last difference. The triangle
inequality in $L^2$ gives
\[
 \begin{split}
 (\E W_r^2)^{1/2}
 &\lesssim_q\sum_{i=1}^J\epsilon_{i-1}\sqrt{mi}
                    +r_0\sqrt{L_j}\\
 &\lesssim_q r\sqrt m+\sqrt{m L_j},
 \end{split}
\]
where we have used $\sum_{i\geq1}2^{-i}\sqrt i<\infty$. Only the
last difference incurs the cost of searching over all supports.
This proves the lemma.\proofend

\subsection{Proof of Lemma \textup{\ref{lem:projected-risk}}}\label{pf:projected-risk}
Fix $\theta\in K$. Write $\mu=(\theta-x_0)/\sigma$ and let
$z=(\widehat\eta-Q\theta)/\sigma$ be the residual error in noise units.
Since $\widehat\eta\in QK$, (\ref{eq:budget}) gives
$z\in Q(T-\mu)\subseteq\kappa S_\mu$. Comparing the squared distances
of $\widehat\eta$ and the feasible point $Q\theta$ from $QY$ gives
\[
 \norm{Qg-z}^2\leq\norm{Qg}^2,\qquad \norm z^2\leq2\ip{g}{z}.
\]
This inequality needs no convexity. In particular $\norm z$ is at
most twice the norm of the noise projected onto $\lin QT$, giving
$\E\norm z^2\leq4\dim(\lin QT)\leq4(n-k)$. Also $\norm z\leq2d$,
which handles $d=0$.

If $\norm z>r$, star-shapedness of $S_\mu$ about zero gives
$rz/(\kappa\norm z)\in S_\mu\cap B(0,r)$. Thus
$r\norm z\leq2\kappa W_r(g)$. For every $r>0$ it follows that
\begin{equation}\label{eq:localrisk}
 \E\norm z^2\lesssim_q r^2+\frac{\E W_r^2}{r^2}.
\end{equation}
For $q=1$ compare the rescaling step in the proof of Bellec~\cite{bellec18},
\href{https://arxiv.org/pdf/1510.08029v3\#page=8}{Theorem~2.3}.
For $q<1$ we rescaled the difference in a dilate of $QT$, not
along a segment joining the truth to the fit inside $QT$.

Substitute $x=r^2$ in (\ref{eq:localrisk}). By
Lemma~\ref{lem:width} and $L_j\lesssim j\log p$, for $0<x\leq d^2$,
\begin{equation}\label{eq:fixedpoint}
 \E\norm z^2\lesssim_q x+\min\left\{j\log p,\,
                 m+\frac{mj\log p}{x}\right\},\qquad
 j\asymp(d^2/x)^{1/\nu}.
\end{equation}
First balance $x$ with $j\log p$. This gives
\[
 x_{\rm ord}=(d^2(\log p)^\nu)^{1/(\nu+1)}
             =d^q(\log p)^{1-q/2}.
\]
Take $x=x_{\rm ord}$ if $x_{\rm ord}\leq d^2$ and use the diameter
bound otherwise. This recovers the order of Proposition~9 of
\cite{zhang}. Next balance $x$ with $mj\log p/x$. Take
\[
 x_{\rm loc}=\bigl(d^2(m\log p)^\nu\bigr)^{1/(2\nu+1)}
             =\bigl(d^{2q}(m\log p)^{2-q}\bigr)^{1/(4-q)}.
\]
We need only treat $x_{\rm loc}<\min\{d^2,x_{\rm ord}\}$.
Since $x_{\rm loc}^{2\nu+1}=m^\nu x_{\rm ord}^{\nu+1}$, this
implies $m<x_{\rm loc}$. Substituting $x=x_{\rm loc}$ into
(\ref{eq:fixedpoint}) gives $\E\norm z^2\lesssim_q x_{\rm loc}$.
All bounds are uniform in $\theta$. Taking the supremum and multiplying
by $\sigma^2$ gives the lemma since $R^*(K,\sigma)=m\sigma^2$.\proofend

\subsection{Proof of Lemma \textup{\ref{lem:kolmogorov}}}\label{pf:kolmogorov}
Put $a=d_{k-1}(T)$ and assume $a>0$. It suffices to
treat $1\leq u\leq c_0 k$ for a small absolute constant $c_0$:
taking $u=\lfloor c_0 k\rfloor$ gives all larger $u$ up to constants,
and for $k<1/c_0$ use (\ref{eq:small}) and $a\leq\rho_0$. This
reduction works without symmetry.

The two terms in (\ref{eq:sparse}) have different roles. We want
many signals, with log cardinality of order $u\log(ek/u)$, separated
at the scale
\[
 r=a\sqrt u\,u^{-1/q},\qquad
 r^2=a^2u^{1-2/q}=d_{k-1}(T)^2u^{-\nu}.
\]
We first select supports $\mathcal I$ giving this separation, then
show that a single ball of radius $r$ contains just as many separated
points of $T$, up to a constant factor in the separation.

\emph{The maximum-volume simplex.}
Choose $k$ of the normalized columns $v_i$, denoted
$w_1,\ldots,w_k$, to maximize
\[
 \vol_k(\conv\{0,w_1,\ldots,w_k\})=\frac{\sqrt{\det(V^\top V)}}{k!},
 \qquad V=[w_1,\ldots,w_k].
\]
The volume is positive since $\dim(\lin T)\geq k$. For $q<1$ the
simplex itself need not lie in $T$; we use only its vertices and
aggregates satisfying (\ref{eq:budget}).

Let $P_{-i}$ project onto the span of the other $k-1$ columns and
put $z_i=(I-P_{-i})w_i$. With that base fixed, the volume is
proportional to the height $\tau_i=\norm{z_i}$. Thus
$\tau_i=\Delta(P_{-i})\geq a$ for every $i$. The dual vectors
$y_i=z_i/\tau_i^2$ satisfy
\[
 \ip{y_i}{w_j}=\mathbf1_{\{i=j\}},\qquad \norm{y_i}=1/\tau_i\leq1/a.
\]

\emph{Choosing well-separated aggregates.}
For each $u$-subset $I$ of $\{1,\ldots,k\}$ form
\[
 x_I=u^{-1/q}\sum_{i\in I}w_i\in T,
\]
where feasibility follows from (\ref{eq:budget}) at $\mu=0$.
If the columns were orthogonal of length $a$, two supports sharing
fewer than $u/2$ indices would differ in at least $u$ coordinates of
weight $u^{-1/q}$, giving squared distance at least
$u(a u^{-1/q})^2=r^2$. For general columns, we certify separation
using the centered dual sums
\[
 f_I=\frac a{\sqrt u}\sum_{i\in I}(y_i-\bar y),\qquad
 \bar y=\frac1k\sum_{i=1}^k y_i.
\]
For a uniform $I$, expanding the square and using
$\sum_i(y_i-\bar y)=0$ gives
\begin{equation}\label{eq:dual-average}
 \E_I\norm{f_I}^2
 =\frac{a^2(k-u)}{k(k-1)}\sum_i\norm{y_i-\bar y}^2
 \leq\frac{a^2}{k}\sum_i\frac1{\tau_i^2}\leq1.
\end{equation}
Thus at least half the supports have $\norm{f_I}\leq2$. A standard
greedy selection among them gives a family $\mathcal I$ of size $J$ with
\[
 \log J\gtrsim u\log(ek/u),\qquad
 |I\cap I'|<u/2\quad(I\ne I').
\]
By duality, $\ip{f_I}{x_{I'}}=r(|I\cap I'|/u-u/k)$. Thus
$|\ip{f_I}{x_{I'}}|\leq r$ for every pair, and for distinct supports
\[
 2\norm{x_I-x_{I'}}\geq\ip{f_I}{x_I-x_{I'}}
 =r\left(1-\frac{|I\cap I'|}{u}\right)>r/2.
\]
Hence the $J$ aggregates have pairwise squared distances at least $r^2/16$.

\emph{Localizing the separated points.}
Separation alone does not make testing difficult: the aggregates
could be spread over a region much larger than $r$. To obtain a
local lower bound on the covering number, consider their positive $\ell_q$-hull
\[
 U=\left\{\sum_{I\in\mathcal I}b_Ix_I:b_I\geq0,\quad
            \sum_I b_I^q\leq1\right\}\subseteq T .
\]
Every $f_I$ is bounded in absolute value by $r$ on $U$ since
$\sum_I b_I\leq1$. Put $c=2^{-1/q}$ and $\delta=c/16$.
The $J$ copies $c x_I+\delta U$ lie in $U$ since $c^q+\delta^q\leq1$.
For $z,z'\in U$ and $I\ne I'$,
\[
 \ip{f_I}{(c x_I+\delta z)-(c x_{I'}+\delta z')}
 >(c/2-2\delta)r=6\delta r .
\]
Since $\norm{f_I}\leq2$, no ball of radius $\delta r$ meets two
copies. Each copy requires $M(U,r)$ such balls. Conversely, refine
a radius-$r$ cover of $U$ one ball at a time. As in the product
argument of Section~\ref{sec:covering}, we obtain
\[
 J M(U,r)\leq M(U,\delta r)
 \leq M(U,r)\sup_{z\in\R^n}M(T\cap B(z,r),\delta r).
\]
Canceling $M(U,r)$ shows that some radius-$r$ ball requires at least
$J$ balls of radius $\delta r$ to cover its intersection with $T$.
If $\delta r\geq r_0=C_q\sqrt m$, the covering estimate after
Lemma~\ref{lem:covering} with $A=I_n$ gives $m\gtrsim_q\log J$.
If $\delta r<r_0$, we already have $m\gtrsim_q r^2$. Thus
\[
 m\gtrsim_q\min\{\log J,r^2\}
 \gtrsim_q\min\{u\log(ek/u),\,d_{k-1}(T)^2u^{-\nu}\},
\]
which proves (\ref{eq:sparse}).

Finally, write (\ref{eq:sparse}) as
$m\geq c_q\min\{f(u),a^2u^{-\nu}\}$ with $f(v)=v\log(ek/v)$.
For $k/m$ sufficiently large, $v=4m/(c_q\log(k/m))$ satisfies
$v\leq k$ and $\log(ek/v)\geq\frac12\log(k/m)$. Since $f$ increases
on $(0,k]$, taking $u=\lceil v\rceil$ gives $c_q f(u)>m$.
Hence $a^2\leq m(1+v)^\nu/c_q$, proving
(\ref{eq:kolmogorov-bound}).\proofend

\begin{remark}[Connection with singular values]\label{rem:harmonic}
\hypertarget{harmonic-mean}{}%
For any linearly independent $w_1,\ldots,w_k\in T$, define $V$ and
the heights $\tau_i$ as above. The estimate (\ref{eq:dual-average})
needs only $a^2\sum_i\tau_i^{-2}\leq k$, not $\tau_i\geq a$ for
every $i$. Thus both bounds in Lemma~\ref{lem:kolmogorov} hold with
$d_{k-1}(T)^2$ replaced by the harmonic mean
\[
 a^2=\frac{k}{\sum_i\tau_i^{-2}}
    =\frac{k}{\tr((V^\top V)^{-1})}
    =\frac{k}{\sum_i s_i(V)^{-2}},
\]
where $s_i(V)$ are the singular values of $V$. For the maximum-volume
simplex, $a\geq d_{k-1}(T)$. The small-$k$ argument still applies
since $a\leq\max_i\tau_i\leq\rho_0$. The identity follows because
$(V^\top V)^{-1}V^\top$ has rows $y_i^\top$ of norm $1/\tau_i$;
see \cite{tao}, \href{https://arxiv.org/pdf/0807.4898v5\#page=39}{Lemma~A.4}.
Maximizing this mean over a finite list of candidate columns is the
$A$-optimal design criterion in \cite{nikolov},
\href{https://arxiv.org/pdf/1802.08318v5\#page=17}{Appendix~A.1}.
\end{remark}

\subsection{Proof of Lemma \textup{\ref{lem:greedy}}}\label{pf:greedy}
Suppose $\Delta_k>0$. For the selected columns $w_1,\ldots,w_k$ in
order, put
\[
 u_i=\frac{(I-P_{i-1})w_i}{\Delta_{i-1}},\qquad
 (Ax)_i=\frac{\ip{u_i}{x}}{\Delta_{i-1}},\qquad 1\leq i\leq k.
\]
The matrix $G$ with rows $(Aw_j)^\top$ is lower triangular with
diagonal one. By greediness,
$|\ip{u_i}{w_j}|\leq\norm{(I-P_{i-1})w_j}\leq\Delta_{i-1}$,
so each row has norm at most $\sqrt k$.

Let $L$ attain $d_r(T)$. The $u_i$ are orthonormal and
$\Delta_{i-1}\geq\Delta_k$, so $\norm{Ax}\leq\norm{x}/\Delta_k$.
Thus each row lies within $d_r(T)/\Delta_k$ of $AL$. Rotating $AL$
into the first $r$ coordinates preserves $|\det G|$ and leaves total
squared norm at most $k d_r(T)^2/\Delta_k^2$ in the last $k-r$ columns.
Hadamard's inequality followed by arithmetic-geometric means in the
two groups of columns gives \cite[Lemma~2.1]{devore}
\[
 1=|\det G|^2\leq
 \left(\frac{k^2}{r}\right)^r
 \left(\frac{k d_r(T)^2}{(k-r)\Delta_k^2}\right)^{k-r}.
\]
Thus for any $0<r<k$,
\[
 \Delta_k^2\leq\frac{k}{k-r}
       \left(\frac{k^2}{r}\right)^{r/(k-r)}d_r(T)^2.
\]
If $r\log(ek)\leq k$, then $r\log k\leq k-r$, so the two factors
are at most $1+1/\log k$ and $e^2$, respectively. This proves
(\ref{eq:qr}).\proofend

\subsection{Proof of Lemma \textup{\ref{lem:ordinary}}}\label{pf:ordinary}
If $\rho_0\leq1$, the normalized risk is at most
$4\rho_0^2\lesssim m$ by (\ref{eq:small}). Otherwise use $P_*$ from
Section~\ref{sec:rank}, put $Q_*=I-P_*$ and define $W_t$ by
(\ref{eq:local}) with $Q=Q_*$. The error $z=\Pi_T(y)-\mu$ of
ordinary nearest neighbor satisfies $\norm z^2\leq2\ip{g}{z}$.
For $\norm z>t>0$, (\ref{eq:budget}) gives
\[
 \frac{tQ_*z}{\kappa\norm z}\in Q_*T_\mu\cap B(0,t).
\]
Splitting the inner product along the two subspaces, we obtain
\[
 t\norm z\leq 2t\norm{P_*g}+2\kappa W_t(g).
\]
Since $\E\norm{P_*g}^2=\rank P_*\leq k_*$, it follows that
\[
 \E\norm z^2\lesssim_q t^2+k_*+\frac{\E W_t^2}{t^2}.
\]

Take $t^2=x=k_*+\sqrt{m\log p}$. We claim that $\E W_t^2\lesssim_q x^2$.
This is immediate if $d_*=0$. Otherwise, by (\ref{eq:rank}),
$x^{2\nu+1}\geq m^{2\nu+1}(\log p/\log\log p)^\nu$.
Thus (\ref{eq:oracle}) and $m\lesssim x$ give
\[
 \frac{d_*^2}{x}\lesssim_q
 1+\left(\frac{x^2}{m\log p}\right)^\nu.
\]
Since $x^2\geq m\log p$, the integer $j=\lceil(d_*^2/x)^{1/\nu}\rceil$
satisfies $j\lesssim_q x^2/(m\log p)$. Lemma~\ref{lem:width}
and $L_j\lesssim j\log p$ now give
\[
 \E W_t^2\lesssim_q m(x+j\log p)\lesssim_q x^2.
\]
This proves (\ref{eq:ordinary}) since $m\gtrsim1$ and the bound is
uniform in $\mu$.\proofend

\subsection{Proof of Theorem \textup{\ref{th:upper}}}\label{pf:upper}
For $k=\rank P$, orthogonality gives the exact decomposition
\[
 R_P=k\sigma^2+\sup_{\theta\in K}
       \E_\theta\norm{\Pi_{QK}(QY)-Q\theta}^2 .
\]
Apply Lemma~\ref{lem:projected-risk} to the second term. The dimension
and radius bounds give $(n-k)\sigma^2$ and $d^2\sigma^2$, up to constants.
Substituting $R^*(K,\sigma)=m\sigma^2$, the powers of $\sigma$ in the
remaining two bounds are $q+2(1-q/2)=2$ and $2q/(4-q)+4\alpha=2$,
respectively. This proves (\ref{eq:refined}).

It remains to choose $P$. If $\Delta(0)\leq1$, the risk of $H_0$ in
the normalized problem is at most $4\Delta(0)^2\lesssim m$ by
(\ref{eq:small}). Otherwise take $P=P_*$ as in Section~\ref{sec:rank}.
If $m\leq\log\log p$, (\ref{eq:oracle}) gives $d_*^2\lesssim_q m$.
Otherwise, by (\ref{eq:oracle}), the last term inside the minimum in
(\ref{eq:refined}) satisfies
\[
 d_*^{2q/(4-q)}(m\log p)^\alpha\lesssim_q
 \left(\frac{m^{\nu+1}(m\log p)^\nu}{(\log\log p)^\nu}\right)^{1/(2\nu+1)}
 =m\left(\frac{\log p}{\log\log p}\right)^{(2-q)/(4-q)}.
\]
Adding the variance $\rank P_*\leq k_*$ and multiplying by $\sigma^2$ proves
Theorem~\ref{th:upper}.\proofend

\subsection{Proof of Theorem \textup{\ref{th:lower}}}\label{pf:lower}
\emph{The unrestricted risk.} Apply (\ref{eq:refined}) with $X=R I_D$
and $P=0$ on the first block. Since $\diam(K_2)\leq2\rho$, we get
\[
 \max\{R_M(K,1),R_{M_\times}(K,1)\}
 \lesssim_q R^q(\log D)^{1-q/2}+\rho^2\asymp_q D^2/b.
\]
For the reverse bound put the uniform prior on the corners. The last
$b$ coordinates are independent and uniform on $\{-\delta,\delta\}$.
Even given all the observations, the smallest probability of a sign
error in each coordinate is $\Phi(-\delta)$, where $\Phi$ is the
standard normal distribution function. Each sign error costs at
least $\delta^2$ in squared loss. Thus
$R^*(K,1)\geq b\delta^2\Phi(-\delta)\gtrsim\rho^2$, proving
(\ref{eq:benchmark}).

To see the extra cost of fitting the second block, write
$u=\theta^{(2)}$, $Z=Y^{(2)}$ and $\widehat u=\Pi_{K_2}(Z)$.
The corner $w=\delta\operatorname{sgn}(Z)$, with either sign at zero,
belongs to $K_2$ even when $q<1$. Comparing the fit with $w$ gives
\[
 \norm{\widehat u-w}^2\leq2\ip{Z-w}{\widehat u-w}
 \leq4\delta^2\sum_{i=1}^b\mathbf1_{\{|Z_i|<\delta\}}.
\]
Indeed, a coordinate with $|Z_i|\geq\delta$ contributes a nonpositive
term to the inner product. Since the Gaussian density is bounded,
$\E_\theta\norm{\widehat u-w}^2=O(b\delta^3)=o(\rho^2)$. Also
$|\E_\theta w_i|=\delta|2\Phi(u_i)-1|\leq\delta|u_i|$. Hence by
Cauchy--Schwarz, uniformly in $\theta\in K$,
\[
 \E_\theta\norm{\widehat u-u}^2
 =\E_\theta\norm{w-u}^2+o(\rho^2)
 =\norm u^2+\rho^2+o(\rho^2).
\]
The loss of the zero estimate is $\norm u^2$. Adding the common
first-block risk and taking suprema proves (\ref{eq:cubecost}).

\emph{The PNN risk.} It remains to prove the lower bound in
(\ref{eq:spikepnn}). Fix a projection $P$ of rank $k$. If $k\geq D$,
its variance alone suffices. Otherwise,
$\sum_{i=1}^D\norm{Pe_i}^2\leq\tr P=k$. Choose $i$ such that
$\norm{Pe_i}^2\leq k/D$ and let $\theta=Re_i$. Then
$\norm{Q\theta}^2\geq D-k$.

For $V=S,U$, put $M_V=\max_{v\in V}\ip{Y}{Qv}$. We claim that with
probability tending to one,
\begin{equation}\label{eq:supports}
 M_S=R\norm{(QY)^{(1)}}_\infty\lesssim D,\qquad
 M_U=\frac{\rho}{\sqrt b}\norm{(QY)^{(2)}}_1\gtrsim\rho\sqrt b.
\end{equation}
For the first inequality, each coordinate of $Qg$ has variance at
most one. A union bound gives $M_S\leq R(R+O(\sqrt{\log D}))$
with probability tending to one.
For the second inequality, observe that, even when $P$ mixes the two
blocks,
\[
 \norm{(QY)^{(2)}}_1\geq\norm{g^{(2)}}_1-\sqrt b\,(\norm{Pg}+R).
\]
Now $\norm{g^{(2)}}_1/b$ converges in probability to $\sqrt{2/\pi}$,
$R^2=D=o(b)$ and $\E\norm{Pg}^2=k=o(b)$. This proves
(\ref{eq:supports}), with constants independent of $P$ and $A$.
Since $\rho\sqrt b=AD$, choosing $A$ sufficiently large gives
$M_U-M_S\gtrsim D$ on this event.

Let $\widehat z=\Pi_{QK}(QY)$. It maximizes
$\ip{Y}{z}-\norm z^2/2$ over $QK$. A maximizing corner of $U$
belongs to $K$, so the maximum is at least $M_U-\rho^2/2$.
On the other hand, since $K\subseteq\conv(S\cup U)$, we can write
$\widehat z=\lambda Qs+(1-\lambda)Qw$, where $s\in S$, $w\in U$
and $0\leq\lambda\leq1$. Thus the maximum is at most
$\lambda M_S+(1-\lambda)M_U$. Comparing the two bounds on the event
in (\ref{eq:supports}) gives
\[
 \lambda\leq\frac{\rho^2}{2(M_U-M_S)}\lesssim\frac{\rho^2}{D}=o(1),
 \qquad \norm{\widehat z}\leq\lambda R+\rho=o(R).
\]
On this event $\norm{\widehat z-Q\theta}^2\geq
\norm{Q\theta}^2-2R\norm{\widehat z}\geq D-k-o(D)$.
The error terms and the failure probability are uniform in $P$. Thus
\[
 R_P\geq k+\E_\theta\norm{\widehat z-Q\theta}^2
       \geq k+(D-k)-o(D)=D-o(D).
\]
Notice the order of the infimum and the supremum. We chose the spike
after fixing $P$, but before observing $Y$.

Combining (\ref{eq:benchmark}) and (\ref{eq:spikepnn}) gives
\[
 \frac{\Rpnn(K,1)}{R^*(K,1)}\asymp_q\frac bD
 \asymp_q\left(\frac{\log p}{\log\log p}\right)^{(2-q)/(4-q)}.
\]
The feasible corners give a lower bound on the score; containment
in the convex hull gives an upper bound. Neither step requires $K$
to be convex. This proves Theorem~\ref{th:lower}.\proofend

\subsection{Proof of Theorem \textup{\ref{th:algorithm}}}\label{pf:algorithm}
If $\Delta_0\leq1$, the normalized risk is at most $4\Delta_0^2
\lesssim m$ by (\ref{eq:small}). Otherwise $m\gtrsim1$. A successful
test at any $1\leq k\leq k_*$ gives $R_{P_k}/\sigma^2\leq
k+4\Delta_k^2\leq5k_*$. If $k_*>k_{\max}$, this covers every
successful test. If none succeeds, Lemma~\ref{lem:ordinary} and
(\ref{eq:balance}) give
\[
 R_0/\sigma^2\lesssim_q k_*+\sqrt{k_* k_{\max}}\lesssim_q k_*.
\]

It remains to show that if $k_*\leq k_{\max}$ the test succeeds by
$k_*$. For bounded $p$ we may ensure $k_*>k_{\max}$ by increasing
$A_q$, since $m\gtrsim1$. For sufficiently large $p$, take
$r=\lfloor k_*/\log(e k_*)\rfloor$. Since $k_*\leq k_{\max}$,
$\log(e k_*)\lesssim\log\log p$. Thus
\[
 \log\frac{r+1}{m}\geq\log\frac{k_*}{m}-\log\log(e k_*)
 \gtrsim_q\log\log p.
\]
In particular $r+1\geq C_qm$. By Lemma~\ref{lem:greedy} and
(\ref{eq:kolmogorov-bound}) with $k=r+1$,
\[
 \Delta_{k_*}^2\lesssim d_r(T)^2
    \lesssim_q m+\frac{m^{\nu+1}}{(\log\log p)^\nu}.
\]
By (\ref{eq:rank}) and (\ref{eq:cutoff}), $k_*\leq k_{\max}$ implies
$m/\log\log p\lesssim A_q^{-1}(\log p/\log\log p)^{1-2\alpha}$.
Since $\nu(1-2\alpha)=\alpha$, we get
$\Delta_{k_*}^2\lesssim_q k_*/A_q$ with a constant independent of
$A_q$. Taking $A_q$ large enough forces the test to succeed by $k_*$.
This argument uses only the order of the cutoff in (\ref{eq:cutoff}).

\emph{Selection of the projection.} Each step of
Algorithm~\ref{alg:pnn} takes $O(np)$ arithmetic operations, for a
total of $O(np(1+k_{\max}))$. For a rational implementation take
$x_0=0$ in regression and $x_0=x_1$ for a general polytope. Replace
$\log p$ in (\ref{eq:cutoff}) by the bit length of $p$ and
$\log\log p$ by the bit length of that integer. These substitutions
change the cutoff by at most a constant factor. For fixed rational
$q$, the ceiling can then be found by comparing fixed integer powers.

The updates require no square roots. If $V$ consists of the selected
input columns, then $P_k=V(V^\top V)^{-1}V^\top$ and the stored
residuals are $(I-P_k)v_i$. The determinant formula for the inverse
shows that the bit lengths of these rational numbers in lowest terms
are polynomial in the input size. Thus the successive updates and
comparisons take polynomial time.

\emph{The fit at $q=1$.} For rational observations use (\ref{eq:qp}).
For real observations and $\rho_0\leq1$ we may simply return $x_0$.
Otherwise $m\gtrsim1$, so a constant error in noise units suffices,
even if $P=0$ and $d$ is large.

Write $w_i=Q\xi_i$, choose $j$ maximizing $\ip{Qy}{w_j}$ and put
$c_i=\ip{Qy}{w_j-w_i}$. Up to an additive constant (\ref{eq:qp})
minimizes
\[
 f(\lambda)=\norm{W\lambda}^2+2\sum_i c_i\lambda_i.
\]
Let $\lambda_*$ be a minimizer and $z_*=W\lambda_*$. If
$\lambda_{*,i}>0$, moving mass from $i$ to $j$ has nonnegative
directional derivative, so $0\leq c_i\leq\ip{z_*}{w_j-w_i}\leq2d^2$.
Discard indices with $c_i>2d^2$ and round the remaining $c_i$ down to
integers. Binary search takes $O(\log(2+d^2))$ comparisons per index,
polynomial in the bit length of the design and noise level regardless
of the magnitude of $y$.

The resulting rational convex quadratic program has a minimizer
$\widehat\lambda$ computable in polynomial time. Rounding decreases
the objective by at most two on the retained simplex, which still
contains $\lambda_*$. By the projection inequality,
\[
 \norm{W\widehat\lambda-z_*}^2
 \leq f(\widehat\lambda)-f(\lambda_*)\leq2.
\]
The normalized risk of the approximate estimator is therefore at
most twice that of the exact estimator plus four. This completes
the proof of Theorem~\ref{th:algorithm}.\proofend

\section*{Acknowledgments} This paper is heavily assisted by the GPT6.3 Astra
model in both proving the main results and writing the manuscript.

\end{document}